\documentclass[11pt,a4paper]{article}

\usepackage[T1]{fontenc}
\usepackage[utf8]{inputenc}
\usepackage{lmodern}
\usepackage{microtype}
\usepackage[a4paper,margin=2.7cm]{geometry}

\usepackage{amsmath,amssymb,amsthm,mathtools}
\usepackage{bm}
\usepackage{physics}
\usepackage{enumitem}
\usepackage{booktabs}
\usepackage{graphicx}
\usepackage{subcaption}
\usepackage{authblk}

\usepackage{xcolor}

\usepackage[colorlinks=true,linkcolor=blue,citecolor=blue,urlcolor=blue]{hyperref}
\usepackage[nameinlink,noabbrev]{cleveref}

\newcommand{\T}{\mathbb{T}}
\newcommand{\R}{\mathbb{R}}
\newcommand{\Z}{\mathbb{Z}}
\renewcommand{\dd}{\,\mathrm{d}}
\newcommand{\E}{\mathbb{E}}
\newcommand{\Ent}{\mathrm{H}}
\newcommand{\EM}{E_{\mathrm{M}}}
\newcommand{\Em}{E_{\mathrm{m}}}
\newcommand{\DOne}{D_1}
\newcommand{\DTwo}{D_2}
\newcommand{\Aopt}{C_{\alpha}^{\mathrm{ABP}}}
\newcommand{\lambdaopt}{\lambda_{\alpha}^{\mathrm{ABP}}}
\newcommand{\bigo}{\mathcal{O}}
\newcommand{\smallo}{\mathrm{o}}

\newtheorem{theorem}{Theorem}[section]
\newtheorem{proposition}[theorem]{Proposition}
\newtheorem{corollary}[theorem]{Corollary}
\newtheorem{lemma}[theorem]{Lemma}
\theoremstyle{remark}
\newtheorem{remark}[theorem]{Remark}

\title{Entropy Dissipation and Exponential Convergence\\
for Adaptive Biasing Dynamics}
\author[1]{Noé Blassel}
\author[2,3]{Louis Carillo}
\author[2,3]{Antonin Coatantiec}
\author[2,3]{Jean-Baptiste Himbert}
\author[2,3]{Tony Lelièvre}
\affil[1]{Mathematics for materials modelling, Institute of Mathematics, EPFL, Lausanne, Switzerland}
\affil[2]{CERMICS, CNRS, ENPC, Institut Polytechnique de Paris, Marne-la-Vallée, France}
\affil[3]{MATHERIALS project-team, Inria Paris, France}

\date{}

\begin{document}

\maketitle

\begin{abstract}
We compare two nonlinear Fokker--Planck equations, corresponding to mean-field idealizations of an Adaptive Biasing Potential (ABP) and a partially biased Adaptive
Biasing Force (ABF) method, with a common stationary measure. Such adaptive methods are used in computational statistical physics for the enhanced sampling of thermodynamic ensembles.
In a minimal setting, under the assumption that conditional and marginal logarithmic Sobolev inequalities hold, we prove long-time exponential decay of a common free energy functional, with explicit lower bounds on the rates. These imply exponential convergence in relative entropy and total variation to the stationary measure.
The proofs rely on a gradient-flow structure shared by the two dynamics, but with different mobility coefficients. We also prove an ordering principle implying that the optimal convergence rate of the ABP dynamics is always at least as large as its ABF counterpart, and at most an explicit multiple thereof. We compare our quantitative decay estimates in various regimes. Numerical experiments illustrate and complement the theoretical results.
\end{abstract}

\section{The adaptive algorithms}

In computational statistical physics, one is often interested in computing
averages with  respect to the Boltzmann--Gibbs measure:
$$\mu(\dd x) = Z^{-1} \exp(-\beta V(x)) \, \dd x$$
where $V: \R^d \to \R$ is a potential function, $\beta^{-1} = k_B T$
is the product of the Boltzmann constant with the temperature, and $Z
= \int \exp(-\beta V(x)) \, \dd x < \infty$ is the normalizing
constant. In many practical cases, computing such averages is difficult
because $d$ is large, and the measure $\mu$ is multimodal. Many
numerical methods have been devised in order to perform this task
\cite{HeninEtAl2022} and we will focus in this work on adaptive
biasing methods. More precisely, we are interested in comparing
theoretically and through simple numerical experiments the relative performances of two types
of adaptive biasing algorithms which are widely used in practice: an adaptive
biasing potential algorithm, and an adaptive biasing force
algorithm \cite{LelievreRoussetStoltz2007}.

Let us now introduce the two adaptive biasing methods of interest. In
order to sample $\mu$ a natural idea is to use averages of the
observables of interest along a dynamics which is ergodic with respect
to $\mu$. The simplest one is the overdamped Langevin
dynamics\footnote{We focus in this work on the overdamped Langevin
  dynamics for simplicity. The presented algorithms are also actually used in
  practice for the underdamped Langevin dynamics.}:
\begin{equation}\label{eq:OL}
  \dd X_t  = -\nabla V(X_t) \dd t + \sqrt{2 \beta^{-1}} \dd W_t.
  \end{equation}
When $\mu$ is multimodal, such time averages may converge too slowly
on accessible simulation time scales: the process typically remains trapped
for long periods in the modes of the target probability, which are
metastable regions for the dynamics. One way to attack this problem is to provide 
additional information through a so-called collective
variable\footnote{We assume for simplicity that $\xi$ is scalar
  valued and periodic (think for example of an angle in a molecule). Vector-valued and nonperiodic collective variables
  are also used in practice, with suitable geometric and confinement
  assumptions; typical examples take values in two- or three-dimensional spaces. It should be possible to extend the theoretical results to more general collective variables, at the expense of additional technicalities, in the spirit of what has been done in~\cite{LelievreRoussetStoltz2008}.}
$$\xi : \R^d \to \T$$
which distinguishes the relevant metastable states. Here and below,
$\T=\R/\Z$ is the one-dimensional torus, equipped with Lebesgue measure.
A useful collective variable should capture the slow transitions while
the conditional distributions at fixed $\xi$ relax rapidly.
Roughly speaking, a good collective variable is such that the
following holds\footnote{This description is not mathematically
  rigorous nor quantitative: one objective of the theoretical analysis performed
  here is to quantify the quality of a collective variable through the
convergence rate of the associated adaptive biasing dynamics.}: if at a given time
$T>0$, $(\xi(X_t))_{0 \le t \le T}$ has correctly sampled $\xi_* \mu$,
then $(X_t)_{0 \le t \le T}$ has also correctly sampled $\mu$.
Here $\xi_* \mu$ denotes the image of
the measure $\mu$ (push-forward) by $\xi$. The idea of the biasing
algorithms we are considering is then to bias the
overdamped Langevin dynamics~\eqref{eq:OL} in order to force the
system to sample correctly $\xi_* \mu$ (namely to explore the range of $\xi$), using a flatter marginal distribution
than $\xi_*\mu$. To do so, a crucial quantity is the potential of mean
force\footnote{The potential of mean force is sometimes called the
  free energy in the physics literature, but we will reserve this name
for the Lyapunov functions which drive the adaptive
dynamics.} (PMF)
$A: \T \to \R$ associated with $\xi$ and $\mu$ and
defined by\footnote{We implicitly assume here that $\xi$ and $V$ are
  sufficiently smooth, with $|\nabla\xi|>0$, and that the integrals introduced below using the co-area formula (see~\eqref{eq:PMF} and~\eqref{eq:A'}) define finite, positive, smooth functions on $\T$.}:
$$\xi_* \mu = \exp(-\beta A(z)) \, \dd z.$$
More explicitly, 
\begin{equation}\label{eq:PMF}
A(z) = - \beta^{-1} \ln \left( \int_{\Sigma(z)} Z^{-1}
  \exp(-\beta V(x)) \delta_{\xi(x) - z}(\dd x) \right)
  \end{equation}
  where $\Sigma(z)=\{x \in \R^d,\, \xi(x)=z\}$ and the $\delta$ measure can be defined using the co-area formula
  (see for example \cite[Chapter~3]{LelievreRoussetStoltz2010}). The bottom line of PMF-based biasing techniques is
  to observe that the biased dynamics (here and in the following,
  $\circ$ denotes the composition operator)
  \begin{equation}\label{eq:FE_biased_OL}
  \dd X_t  = -\nabla \left(V-A\circ \xi\right) (X_t) \dd t + \sqrt{2 \beta^{-1}} \dd W_t
  \end{equation}
admits as a stationary state $Z^{-1} \exp(-\beta (V-A \circ \xi)(x))
\, \dd x$, and that, by definition of $A$, the image of this measure by
$\xi$ is the uniform law on the torus: the multimodality of the target
measure $\mu$ along $\xi$ is completely erased. If $\xi$ is well
chosen, one thus expects averages along the biased
dynamics~\eqref{eq:FE_biased_OL} to quickly converge to their
equilibrium value, and a simple reweighting (importance sampling)
allows to estimate averages with respect to $\mu$ much more
efficiently.

As we will see below, in practice, one can also use only
a fraction of the PMF in the biasing force, namely a drift term $-\nabla
\left(V-\frac{\alpha}{1+\alpha} A\circ \xi\right)$ where $\alpha >0$
controls the amount of PMF which is subtracted (this idea was
originally introduced in the well-tempered metadynamics~\cite{BarducciBussiParrinello2008}). In this case, the targeted stationary state is
\begin{equation}\label{eq:targeted_SS}
  \frac{1}{Z_\alpha} \exp\left(-\beta \left(V- \frac{\alpha}{1+\alpha}A \circ \xi
  \right)(x) \right)
\, \dd x
\end{equation}
where $\displaystyle Z_\alpha=\int_{\R^d} \exp\left(-\beta \left(V- \frac{\alpha}{1+\alpha}A \circ \xi
  \right)(x) \right)\, \dd x$ is the normalizing constant.
Indeed, in practice, it may be more efficient not to
target a uniform law in the collective variable space, but a law which still penalizes
the very high potential of mean force regions, while flattening the potential of mean force
barriers between metastable states. For further use, let us mention
that the derivative of $A$ (sometimes called the mean force) admits an explicit expression, which can be
interpreted as a conditional expectation:
\begin{equation}\label{eq:A'}
  A'(z)=\frac{\displaystyle \int_{\Sigma(z)} f(x) \exp(-\beta V(x))
    \delta_{\xi(x)-z}(\dd x)}{\displaystyle\int_{\Sigma(z)}\exp(-\beta V(x))
    \delta_{\xi(x)-z}(\dd x)} = \E_{\mu} (f(X) | \xi(X)=z)
\end{equation}
where $f$ (the so-called local mean force) is defined by:
\begin{equation}\label{eq:f}
  f= \frac{\nabla V \cdot \nabla \xi}{|\nabla \xi|^2} - \beta^{-1}
  \nabla \cdot \left( \frac{\nabla \xi}{|\nabla \xi|^2}\right).
\end{equation}
We refer for example to \cite[Section~3.2.2]{LelievreRoussetStoltz2010} for a derivation of~\eqref{eq:A'}--\eqref{eq:f}
using the co-area formula.

The difficulty with the strategy described above is that $A$ is unknown. Actually,
computing the potential of mean force is one of the main objectives of molecular
dynamics simulations \cite{HeninEtAl2022,LelievreRoussetStoltz2010,ChipotPohorille2007}. This is where the
  adaptive features of the dynamics of interest appear. The bottom line of 
 PMF-based adaptive biasing procedures is, at a given time $t$, to bias the
  dynamics~\eqref{eq:OL} using an approximation $A_t$ of $A$ computed with
  the information contained in the visited configurations up to time $t$. There are actually two
  families of methods \cite{LelievreRoussetStoltz2007}: adaptive biasing force methods aim to directly
  approximate $A'$ \cite{DarvePohorille2001,HeninChipot2004,ComerEtAl2015},
  adaptive biasing potential methods aim to approximate $A$ \cite{LaioParrinello2002,BarducciBussiParrinello2008,InvernizziParrinello2020,WangLandau2001}.

  Let us now introduce the two potential of mean force adaptive biasing methods we
  will be interested in. Both dynamics will rely on a positive
  parameter $\alpha > 0$ which will control the amount of potential of mean force
  subtracted from $V$, as explained above.
 
  The adaptive biasing potential
  dynamics is the following:
  \begin{equation}\label{eq:ABP}
    \left\{
      \begin{aligned}
        \dd X_t & = -\nabla \left(V+ \frac{\alpha}{\beta} \ln
          (\psi^\xi_t) \circ \xi\right) (X_t) \dd t + \sqrt{2 \beta^{-1}}
        \dd W_t ,\\
        \xi(X_t) &\sim \psi^\xi_t(z) \, \dd z.
      \end{aligned}
      \right.
    \end{equation}
    In words, $\psi^\xi_t$ is the density of the random variable
    $\xi(X_t)$. This dynamics is derived in
    \cite{LelievreLinMonmarche2026} as the Wasserstein gradient flow
    of a free energy functional. As explained in the latter work, it is strongly related to
    the so-called OPES-E strategy which has been recently introduced
    in \cite{InvernizziParrinello2022}. The idea is to penalize already
    visited states in the collective variable space, in order to force $\xi(X_t)$ to
    visit the whole range of $\xi$. At equilibrium, one expects the
    density of $X_t$ to converge to $\psi_\infty$ which satisfies:
    $$\psi_\infty \varpropto \exp (- \beta V -\alpha \ln
    \psi^\xi_\infty \circ \xi).$$
    Taking the push-forward of this relation along $\xi$, one can
    identify the marginal and then the full stationary density:
    \[
    \psi_\infty^\xi(z)\propto e^{-\beta A(z)/(1+\alpha)},
    \qquad
    \psi_\infty(x)\propto
    e^{-\beta\left(V(x)-\frac{\alpha}{1+\alpha}A(\xi(x))\right)}.
    \]
    This is exactly the targeted stationary state~\eqref{eq:targeted_SS}.

The adaptive biasing force method is based on the
formula~\eqref{eq:A'}--\eqref{eq:f} for $A'$ and the remark that 
the conditional law at fixed $\xi=z$ is unchanged when the Gibbs
potential $V$ is replaced by $V+W\circ\xi$, for any biasing potential
$W$: the
formula~\eqref{eq:A'} thus remains true for this biased law (keeping the formula~\eqref{eq:f} for the local mean force $f$). It is thus natural to introduce the
following ABF dynamics:
  \begin{equation}\label{eq:ABF}
    \left\{
      \begin{aligned}
        \dd X_t & = -\left( \nabla  V - \frac{\alpha}{1+\alpha} (A_t' \circ
          \xi) \,  \nabla \xi \right) (X_t) \dd t + \sqrt{2 \beta^{-1}}
        \dd W_t ,\\
        A_t'(z) & = \E(f(X_t) | \xi(X_t)=z).
      \end{aligned}
      \right.
    \end{equation}
The added force compensates a fraction of the conditional mean force
along the collective variable.\footnote{The notation $A_t'$ denotes the
conditional expectation as defined in~\eqref{eq:ABF}; on $\T$, it need not have zero spatial
average away from equilibrium (thus it need not be the derivative of a
periodic function). Similarly, if we consider a higher dimensional (vector valued) collective variable~$\xi$, the mean force $\nabla A$ is indeed a gradient, but the instantaneous bias which is used to bias the ABF dynamics is not a gradient in general. \label{footnote:A'}} If $A_t'$ admits a periodic limit $A_\infty'$, then it is expected (from the dynamics on $X_t$) that the density of $X_t$ converges (up to a normalizing constant) to $\exp\left(-\beta (V-\frac{\alpha}{\alpha+1} A_\infty\circ \xi )\right)$, and thus (from the formula defining $A_t'$), one gets $A_\infty'=A'$: the expected stationary state for this partially biased ABF dynamics is thus again~\eqref{eq:targeted_SS}.

The two dynamics~\eqref{eq:ABP} and~\eqref{eq:ABF} can be seen as
idealized versions of, respectively, the actual OPES-E~\cite{InvernizziParrinello2022} and (partially biased) ABF dynamics~\cite{DarvePohorille2001,HeninChipot2004,ComerEtAl2015} which are
indeed used in practice. They are idealized in three ways: (i) we
consider the overdamped Langevin dynamics instead of the Langevin
dynamics; (ii) we focus on the continuous-in-time dynamics, and do not
discuss time discretizations; (iii) the biases $\psi^\xi_t$ and $A_t'$
are defined by exact marginals and exact conditional
expectations. Concerning this latter point, let us insist on the fact
that in practice, those quantities are typically approximated
using appropriate estimators (histogram methods, kernel-based methods,
etc.) and discretizations relying on many replicas (interacting
particle systems) or time averages (self-interacting stochastic
processes). The interest of this idealized setting is that we can
focus on the fundamental ingredients of these biasing methods, and
compare them on an equal footing, in particular in terms of convergence
analysis, see Section~\ref{sec:CV}.

Let us now summarize the main theoretical results of this work. In a
simple two-dimensional periodic setting where~$\xi(x_1,x_2)=x_1$ (see
Section~\ref{sec:setting}), and under logarithmic Sobolev inequalities
for the conditional and marginal equilibrium distributions together
with a bound on the coupling between the two variables, we show that
the free energy gap
$\mathcal F_\alpha(\psi_t)-\mathcal F_\alpha(\psi_\infty)$ decays
exponentially fast along both dynamics, with explicit lower bounds
$\lambda_\alpha^{\rm ABP}$ and $\lambda_\alpha^{\rm ABF}$ on the decay
rates, see Theorems~\ref{thm:exponential-convergence}
and~\ref{thm:abf-exponential-convergence}. Here, $\psi_t$ is the density of the ABP or ABF process at time $t$, and $\mathcal F_\alpha$ is a free energy functional, see Equation~\eqref{eq:free-energy} below.  The proofs rely on the fact
that the two dynamics can be written as gradient
flows of the same free energy functional $\mathcal F_\alpha$, with
different mobilities.
This common structure allows us to compare the two dynamics. Starting
from the same density, the instantaneous free energy dissipation of
the ABP dynamics is at least that of the ABF dynamics, and at most
$1+\alpha$ times larger
(Proposition~\ref{prop:compare_dissipations}). As a consequence,
denoting by $\Lambda_\alpha^{\rm ABP}$ and $\Lambda_\alpha^{\rm ABF}$
the optimal constants in the free energy dissipation inequalities
(see~\eqref{eq:optimal-rate-abx}), we obtain in
Corollary~\ref{cor:optimal-rate-comparison} that
\[
1\leq \frac{\Lambda_\alpha^{\rm ABP}}{\Lambda_\alpha^{\rm ABF}}\leq 1+\alpha.
\]
In this sense, the ABP dynamics converges at least as fast as the ABF
dynamics, with a gain of at most a factor $1+\alpha$. 

In Section~\ref{sec:num_exp}, we first solve these idealized equations
numerically, and then simulate particle implementations with
history-based estimators, which are not covered by the analysis but are more realistic.
The predicted dependence of the speedup of ABP over
ABF on~$\alpha$ and on the coupling is recovered quantitatively in the idealized case, and at least qualitatively in the particle implementations. Moreover, we notice that 
in the particle simulations, the faster relaxation of the law for ABP does not translate into a faster estimation of the potential of mean force: the estimator in ABF is faster and more accurate. This suggest the use of an hybrid method using 
ABP dynamics but constructing the potential mean force with the ABF estimator, in the spirit of previous works~\cite{hulm2025combining, FuEtAl2019}.

Let us conclude this introductory section by commenting on previous
mathematical results. The ABP scheme and its Wasserstein formulation are studied in
\cite{LelievreLinMonmarche2026}. That work treats regularized overdamped
and kinetic dynamics, and discusses the nonregularized overdamped
equation separately in~\cite[Appendix~C]{LelievreLinMonmarche2026}. Here we obtain a direct coercivity
estimate for the nonregularized overdamped equation, without a
small-coupling condition.
The fully biased overdamped ABF dynamics is studied in
\cite{LelievreRoussetStoltz2008}. Here, we consider a partially biased ABF dynamics,
which yields the same equilibrium as ABP and admits a formal
gradient-flow representation.

\section{Convergence analysis}\label{sec:CV}

In this section, we compare the two adaptive strategies from a
theoretical perspective, by comparing their convergence rates to
equilibrium. We rely on entropy techniques, in the spirit of the
original paper \cite{LelievreRoussetStoltz2008}. In order to keep the analysis simple, we consider a simple
setting (described precisely in Section~\ref{sec:setting}) where the collective variable is simply given by the
projection onto the first coordinate. Extending the estimates to
nonlinear or vector-valued collective variables requires additional
geometric assumptions; see \cite{LelievreRoussetStoltz2008,LelievreZhang2019}
for related analyses. Such extensions are beyond the scope of this
work. We then provide in Sections~\ref{sec:ABP_CV} and~\ref{sec:ABF_CV} the convergence results for the ABP and ABF dynamics respectively. Finally, these convergence results are compared in Section~\ref{sec:rate-comparison}.

The theoretical findings from this section will be compared with
numerical simulations in Section~\ref{sec:num_exp}.

\subsection{Setting, outline of the convergence analysis, and assumptions}\label{sec:setting}

In this section, we provide the common setting to analyze the longtime behavior of the ABP and ABF dynamics, as well as common assumptions and tools that will be used in the proofs.

\paragraph{Setting.}
In Section~\ref{sec:CV}, we consider for simplicity a two-dimensional periodic configuration space\footnote{All the results actually hold in the more general setting $(x_1,x_2)\in \T\times \T^{d-1}$, without any modification. One can also easily generalize the analysis to the case $(x_1,x_2)\in \T\times \R^{d-1}$, assuming that $\|\partial_{12}V\|_{L^\infty(\T\times \R^{d-1})} < \infty$, so that $M$ is well defined, see Equation~\eqref{eq:M-def}.\label{footnote:general-domain}}:
\[
x=(x_1,x_2)\in\T^2.
\]
The potential function $V:\T^2\to\R$ is assumed to be smooth, and we
set $\beta=1$. The collective variable
is simply $$\xi:
\left\{
  \begin{aligned}
    \T^2 &\to \T\\
    (x_1,x_2) &\mapsto x_1.
  \end{aligned}
\right.
$$
Adding a constant to $V$, we assume without loss of generality that
$\int_{\T^2}\exp(-V)=1$.
The associated potential of mean force~\eqref{eq:PMF} is thus
\begin{equation}
A(x_1)
=
-\ln\left(
\int_{\T}e^{-V(x_1,x_2)}\,\dd x_2
\right).
\label{eq:pmf}
\end{equation}
Its derivative (the mean force, see~\eqref{eq:A'}) is
\begin{equation}
A'(x_1)
=
\int_{\T}
\partial_1V(x_1,x_2)\,
\frac{e^{-V(x_1,x_2)}}
{\displaystyle\int_{\T}e^{-V(x_1,y)}\,\dd y}
\,\dd x_2.
\label{eq:pmf-derivative}
\end{equation}

We
will consider adaptive dynamics which admit as a stationary state
\begin{equation}
\psi_\infty(x_1,x_2)
=
\frac{1}{Z_\alpha}
\exp\left(
-V(x_1,x_2)
+
\frac{\alpha}{1+\alpha}A(x_1)
\right)
\label{eq:stationary}
\end{equation}
for a parameter $\alpha\geq0$, where
\[
Z_\alpha
=\int_{\T^2}\exp\left(-V+\frac{\alpha}{1+\alpha}A\right)\dd x
=\int_{\T}\exp\left(-\frac{A(x_1)}{1+\alpha}\right)\dd x_1.
\]
Its $x_1$-marginal is
\begin{equation}
\psi_\infty^1(x_1)
=
\frac{1}{Z_\alpha}
\exp\left(
-\frac{1}{1+\alpha}A(x_1)
\right).
\label{eq:stationary-marginal}
\end{equation}

In particular, increasing $\alpha$ increases the effective temperature of
the marginal distribution along $x_1$ by a factor $1+\alpha$. Moreover,
\begin{equation}
\frac{\psi_\infty(x_1,x_2)}{\psi_\infty^1(x_1)}
=
e^{-V(x_1,x_2)+A(x_1)} = \frac{e^{-V(x_1,x_2)}}{\displaystyle \int_{\T}
  e^{-V(x_1,y)} dy},
\label{eq:conditional-equilibrium}
\end{equation}
so the conditional equilibrium distribution of $x_2$ given $x_1$ is
independent of $\alpha$. We denote this conditional density by
$\psi_\infty(\cdot | x_1)$.

\paragraph{The free energy functional $\mathcal F_\alpha$.}
We use the following free energy functional:
for any probability density $\psi$,
\begin{equation}
\mathcal F_\alpha(\psi)
=
\int_{\T^2}V\psi
+
\int_{\T^2}\psi\ln\psi
+
\alpha\int_{\T}\psi^1\ln\psi^1.
\label{eq:free-energy}
\end{equation}
A simple computation shows that:
\begin{equation}\label{eq:Falpha_Ent}
  \mathcal F_\alpha(\psi)= \Ent(\psi\mid\psi_\infty)
+
\alpha\Ent(\psi^1\mid\psi_\infty^1) -(1+\alpha) \ln Z_\alpha,
\end{equation}
where we use the notation $\Ent$ to denote the relative entropy.  For two probability densities $f$ and $g$ on the same space, the
relative entropy is defined by
\begin{equation}
\Ent(f\mid g)
=
\int f\ln\left(\frac{f}{g}\right).
\label{eq:relative-entropy}
\end{equation}
We use the convention $0\ln0=0$, and set $\Ent(f\mid g)=+\infty$
when $f$ is not absolutely continuous with respect to $g$.
Then $\Ent(f\mid g)\geq0$, with equality if and only if $f=g$
almost everywhere. More quantitatively, let us recall that the entropy controls the square total variation norm (this is the Csiszár-Kullback-Pinsker inequality):
$$\left(\int|f-g|\right)^2 \le 2 \Ent(f\mid g).$$

In particular, $\psi_\infty$ is the unique minimizer of $\mathcal
F_\alpha$ and
$\mathcal F_\alpha(\psi_\infty)=-(1+\alpha)\ln Z_\alpha$.
In the following, we will refer to
$$  \mathcal F_\alpha(\psi)-  \mathcal F_\alpha(\psi_\infty)=\Ent(\psi\mid\psi_\infty)
+
\alpha\Ent(\psi^1\mid\psi_\infty^1) $$
as the free energy gap. Let us notice that the free energy gap   $\mathcal F_\alpha(\psi)-  \mathcal F_\alpha(\psi_\infty)$  controls the relative entropy $\Ent(\psi\mid\psi_\infty)$, and thus the square total variation distance  $\left(\int|\psi-\psi_\infty|\right)^2$.
On the space of unit-mass densities, functional derivatives are defined
up to a constant. We choose the following representative
throughout:
\begin{equation}
  \begin{aligned}
    \frac{\delta \mathcal F_\alpha}{\delta \psi}(\psi) &=\ln
    \left(\frac{\psi}{\psi_\infty}\right) + \alpha \ln
    \left(\frac{\psi^1}{\psi_\infty^1}\right) \\ 
    &= V + \ln \psi + \alpha \ln
    \psi^1 + (1+\alpha)  \ln Z_\alpha.
    \end{aligned}
\label{eq:delta_free-energy}
\end{equation}
Notice that for any smooth, positive density-valued map~$t\mapsto \psi_t$,
\begin{equation}
\label{eq:func_derivative}
    \frac{\dd}{\dd t}\mathcal F_\alpha(\psi_t) = \int_{\T^2}\frac{\delta\mathcal F_\alpha}{\delta\psi}(\psi_t)\partial_t\psi_t.
\end{equation}

\paragraph{General strategy of the convergence proofs.}
The general strategy of the convergence proofs will be to identify a gradient flow structure in the adaptive dynamics of the form
$$\partial_t \psi_t = \nabla \cdot \left( \psi_t M[\psi_t] \nabla \frac{\delta \mathcal F_\alpha}{\delta \psi}(\psi_t) \right)$$
where, for any density $\psi$, $M[\psi]$ is a self-adjoint positive mobility operator on  $L^2(\psi;\R^2)$. Thus, by integrating by parts,
\begin{equation*}
  \begin{aligned}
      \frac{\dd}{\dd t}\left(\mathcal F_\alpha(\psi_t) - \mathcal F_\alpha(\psi_\infty) \right)
      &= \int_{\T^2}\frac{\delta\mathcal F_\alpha}{\delta\psi}(\psi_t) \nabla \cdot \left( \psi_t M[\psi_t] \nabla \frac{\delta \mathcal F_\alpha}{\delta \psi}(\psi_t) \right)\\
      &=-\int_{\T^2} \nabla \frac{\delta\mathcal F_\alpha}{\delta\psi}(\psi_t)^T   M[\psi_t] \nabla \frac{\delta \mathcal F_\alpha}{\delta \psi}(\psi_t) \, \psi_t \le 0.
\end{aligned}
\end{equation*}
For both the ABP and ABF dynamics, we will be able to prove functional inequalities of the form
$$\left(\mathcal F_\alpha(\psi) - \mathcal F_\alpha(\psi_\infty) \right) \le \frac{1}{\lambda} \int_{\T^2} \nabla \frac{\delta\mathcal F_\alpha}{\delta\psi}(\psi)^T   M[\psi] \nabla \frac{\delta \mathcal F_\alpha}{\delta \psi}(\psi) \, \psi$$
which will then yield exponential convergence results with rate $\lambda$ by Gronwall's lemma. These inequalities will rely on a set of common assumptions that we now introduce.

\paragraph{The three fundamental assumptions.}
Let us now state the three fundamental assumptions that will be used
to prove the convergence of the ABP and ABF methods. The proofs will
rely on so-called entropy techniques \cite[Chapter~9]{Villani2003} and logarithmic Sobolev inequalities~\cite{BGL}.

First, we assume that the conditional equilibrium distributions $\psi_\infty(\cdot | x_1)$
satisfy, uniformly in $x_1$, a log-Sobolev inequality with constant
$\rho>0$: for any $x_1 \in \T$, for any probability density $q: \T \to [0,\infty)$,
\begin{equation}
\Ent(q\mid \psi_\infty(\cdot | x_1))
\leq
\frac{1}{2\rho}
\int_{\T}
\left|
\partial_2\ln\left(\frac{q}{\psi_\infty(\cdot | x_1)}\right)
\right|^2q\,\dd x_2.
\label{eq:conditional-lsi}
\end{equation}
This assumption can be seen as a way to measure the quality of the
choice of the collective variable: if $\xi$ is well-chosen, most of
the multimodality of the measure $\mu$ is along $\xi$, and the
conditional measures should be easy to sample, which should translate
into a large $\rho$.

Second, we also assume that the equilibrium marginal $\psi_\infty^1$ satisfies a
log-Sobolev inequality with constant $R_\alpha>0$:  for any probability density $\eta: \T \to [0,\infty)$,
\begin{equation}
\Ent(\eta\mid\psi_\infty^1)
\leq
\frac{1}{2R_\alpha}
\int_{\T}
\left|
\partial_1\ln\left(\frac{\eta}{\psi_\infty^1}\right)
\right|^2\eta\,\dd x_1.
\label{eq:marginal-lsi}
\end{equation}
Roughly speaking, the constant $R_\alpha$ quantifies the amount of remaining
multimodality along~$\xi$, after biasing by $-\frac{\alpha}{1+\alpha}
A(x_1)$.

Finally, in addition to the first two parameters $\rho$ and $R_\alpha$, we also introduce the coupling parameter
\begin{equation}
M:=\|\partial_{12}V\|_{L^\infty(\T^2)}<\infty.
\label{eq:M-def}
\end{equation}
Notice that $M<\infty$ since $V$ is assumed to be smooth on $\T^2$.
This parameter $M$ measures how much the dynamics along $\xi$ are
coupled to the remaining degrees of freedom. Specifically, in the
simple setting where $\xi(x_1,x_2)=x_1$, $M=0$ implies $V(x_1,x_2)=V_1(x_1)+V_2(x_2)$,
so the coordinate dynamics are independent (for the unbiased and biased dynamics): if the initial law is a product of two probability density functions in $x_1$ and $x_2$, this remains true for all positive time. Moreover, in this separable case, the two marginals evolve separately, for the unbiased and biased dynamics. 

Let us recall that on the compact torus with smooth $V$, positive uniform conditional
and marginal log-Sobolev constants exist by bounded perturbation of
the uniform measure. Their sizes, rather than their existence, matter
for the estimates. These micro--macro ingredients are used in
\cite{LelievreRoussetStoltz2008,Lelievre2009}; uniform log-Sobolev
inequalities also play a central role in mean-field Langevin analysis
\cite{Chizat2022}. For later use, the Holley--Stroock perturbation lemma
\cite{HolleyStroock1987}, applied to the sharp log-Sobolev inequality
for the uniform measure on the unit torus, gives the admissible choice
\begin{equation}
R_\alpha=4\pi^2\exp\left(-\frac{\operatorname{osc}A}{1+\alpha}\right),
\qquad \operatorname{osc}A=\sup A-\inf A.
\label{eq:explicit-marginal-lsi}
\end{equation}
In particular, $R_\alpha\to4\pi^2$ for this choice as $\alpha\to\infty$.

Let us finally emphasize that all convergence statements below concern smooth positive solutions of
unit mass on their interval of existence; existence and regularity
for the nonregularized equations are not proved here. In particular, $\psi_0$ is supposed to be smooth positive and with
unit mass.

\paragraph{Macroscopic and microscopic entropies.}

In the following, we will need some basic results on entropies, that we recall here. For any probability density $\psi$, the marginal, or macroscopic, entropy is defined by
\begin{equation}
\EM(\psi)
:=
\Ent\left(\psi^1\mid\psi_\infty^1\right).
\label{eq:macro-entropy}
\end{equation}
For each $x_1$, recall the definitions of the conditional densities:
\begin{equation}
\psi(x_2|x_1)
:=
\frac{\psi(x_1,x_2)}{\psi^1(x_1)},
\qquad
\psi_\infty(x_2|x_1)
:=
\frac{\psi_\infty(x_1,x_2)}{\psi_\infty^1(x_1)}.
\label{eq:conditional-densities}
\end{equation}
The microscopic, or conditional, entropy is
\begin{equation}
\Em(\psi)
:=
\int_{\T}
\Ent\left(\psi(\cdot | x_1)\mid \psi_\infty(\cdot | x_1)\right)
\psi^1(x_1)\,\dd x_1.
\label{eq:micro-entropy}
\end{equation}
We refer to \cite{Lelievre2009} for a discussion of these two types of entropies.

\begin{lemma}[Entropy decomposition]
\label{lem:entropy-decomposition}
The full entropy decomposes as
\begin{equation}
\Ent(\psi\mid\psi_\infty)
=
\EM(\psi)+\Em(\psi).
\label{eq:entropy-chain-rule}
\end{equation}
\end{lemma}

\begin{proof}
Equation~\eqref{eq:entropy-chain-rule} is a direct consequence of the
definition of the entropies. It is sometimes called the entropy chain rule.
\end{proof}

Let \begin{equation}\label{eq:Dm}D_m(\psi):=\int_{\T^2} \left|\partial_2 \ln \left(\frac{\psi(\cdot|x_1)}{\psi_\infty(\cdot|x_1)} \right)\right|^2 \psi \, \dd x = \int_{\T^2} \left|\partial_2 \ln \left(\frac{\psi}{\psi_\infty} \right)\right|^2  \psi \, \dd x.
\end{equation}
The equality holds since 
\[
\partial_2
\ln
\left(
\frac{\psi(\cdot|x_1)}{\psi_\infty(\cdot | x_1)}
\right)
=
\partial_2
\ln
\left(
\frac{\psi}{\psi_\infty}
\right).
\]

\begin{lemma}[Microscopic log-Sobolev inequality]
\label{lem:microscopic-coercivity}
Under the conditional log-Sobolev inequality
\eqref{eq:conditional-lsi},
\begin{equation}
\Em(\psi)
\leq
\frac{1}{2\rho}D_m(\psi).
\label{eq:micro-coercivity}
\end{equation}
\end{lemma}

\begin{proof}
Integration of Equation~\eqref{eq:conditional-lsi} (applied to $q=\psi(\cdot|x_1)$) with respect to
$\psi^1(x_1)\,\dd x_1$ gives Equation~\eqref{eq:micro-coercivity}.
\end{proof}

\paragraph{Instantaneous mean force.}
Let us conclude this preliminary section with an estimate that will be useful to analyze the longtime convergence of both ABP and ABF dynamics.

Recall that the mean force~\eqref{eq:pmf-derivative} satisfies:
\begin{equation}
A'(x_1)
=
\int_{\T}
\partial_1V(x_1,x_2)\,
\psi_\infty(x_2|x_1)\,\dd x_2.
\label{eq:equilibrium-mean-force}
\end{equation}
For any probability density function $\psi$, let us define the instantaneous mean force\footnote{Of course, $A'=A'[\psi_\infty]$. Let us however emphasize (see also Footnote~\ref{footnote:A'}) that $A'$ is indeed the derivative of the periodic function $A$ while, in general, $A'[\psi]$ is not the derivative of a periodic function.} as
\begin{equation}
A'[\psi](x_1)
:=
\int_{\T}
\partial_1V(x_1,x_2)\,
\psi(x_2|x_1)\,\dd x_2.
\label{eq:instantaneous-mean-force}
\end{equation}
The next lemma gives an estimate of the difference between $A'[\psi]$ and $A'$ in terms of the difference between $\psi$ and $\psi_\infty$.

\begin{lemma}[Control of the mean-force error]
\label{lem:mean-force-error}
The instantaneous and equilibrium mean forces satisfy
\begin{equation}
\int_{\T^2}|A'[\psi]-A'|^2\psi \, \dd x =\int_{\T}|A'[\psi]-A'|^2\psi^1 \, \dd x_1
\leq
\frac{M^2}{\rho^2}D_m(\psi).
\label{eq:mean-force-D2}
\end{equation}
\end{lemma}

\begin{proof}
The equality is obvious since both $A'[\psi]$ and $A'$ are functions of $x_1$.  The proof of the inequality is standard (see \cite[Lemma~10]{LelievreRoussetStoltz2008}). Let us recall it for the sake of completeness.
For each fixed $x_1$, the function
\[
x_2\longmapsto\partial_1V(x_1,x_2)
\]
is $M$-Lipschitz for the geodesic distance on $\T$.
Hence,
\begin{align}
|A'[\psi](x_1)-A'(x_1)|
&\leq
M\,W_1\left(\psi(\cdot|x_1),\psi_\infty(\cdot | x_1)\right)
\leq
M\,W_2\left(\psi(\cdot|x_1),\psi_\infty(\cdot | x_1)\right)
\label{eq:mean-force-wasserstein}
\end{align}
where $W_1$ and $W_2$ are the Wasserstein distances for the geodesic
distance on $\T$.

The conditional log-Sobolev inequality~\eqref{eq:conditional-lsi}
implies the Talagrand inequality \cite[Theorem~1]{OttoVillani2000}
\begin{equation}
W_2^2\left(\psi(\cdot|x_1),\psi_\infty(\cdot | x_1)\right)
\leq
\frac{2}{\rho}
\Ent\left(\psi(\cdot|x_1)\mid \psi_\infty(\cdot | x_1)\right).
\label{eq:talagrand}
\end{equation}
It follows that
\[
|A'[\psi](x_1)-A'(x_1)|^2
\leq
\frac{2M^2}{\rho}
\Ent\left(\psi(\cdot|x_1)\mid \psi_\infty(\cdot | x_1)\right).
\]
After integration against $\psi^1$,
\begin{equation}
\int_{\T}|A'[\psi]-A'|^2\psi^1
\leq
\frac{2M^2}{\rho}\Em(\psi).
\label{eq:mean-force-entropy}
\end{equation}
Using Equation~\eqref{eq:micro-coercivity} proves
Equation~\eqref{eq:mean-force-D2}.
\end{proof}

\subsection{Convergence of the Adaptive Biasing Potential Method}\label{sec:ABP_CV}

Let us consider the ABP dynamics~\eqref{eq:ABP}. In our specific
setting, it writes:
  \begin{equation}\label{eq:ABP_2d}
    \left\{
      \begin{aligned}
        \dd X^1_t & = -\partial_1 V(X^1_t,X^2_t) \dd t - \alpha
        \partial_1 \ln       (\psi^1_t) (X^1_t) \dd t + \sqrt{2}
        \dd W^1_t ,\\
        \dd X^2_t & = -\partial_2 V(X^1_t,X^2_t) \dd t + \sqrt{2}
        \dd W^2_t ,\\
        X^1_t &\sim \psi^1_t(x_1) \, \dd x_1.
      \end{aligned}
      \right.
    \end{equation}
Let us denote by  $\psi_t(x_1,x_2)$ the probability density of
$X_t=(X^1_t,X^2_t)$. In particular, 
\[
\psi_t^1(x_1)
:=
\int_{\T}\psi_t(x_1,x_2)\,\dd x_2
\]
is the marginal density along the collective variable $x_1$.
The nonlinear Fokker--Planck equation which rules the evolution of the
ABP dynamics~\eqref{eq:ABP_2d} is thus
\begin{equation}\label{eq:ABP_fp}
\partial_t\psi_t
=
\nabla\cdot\left(\psi_t\nabla V\right)
+\Delta\psi_t
+\alpha\,\partial_1
\left(
\psi_t\,\partial_1\ln\psi_t^1
\right).
\end{equation}
One can check that the measure $\psi_\infty$ defined by
Equation~\eqref{eq:stationary} is indeed a stationary state
for~\eqref{eq:ABP_fp}. The objective of this section is to prove
and quantify the convergence of $\psi_t$ to $\psi_\infty$.

\subsubsection{Gradient flow structure}\label{sec:ABP_GF}

Before stating the convergence result for the
dynamics~\eqref{eq:ABP_fp}, let us mention an important fact~\cite{LelievreLinMonmarche2026}.
This equation is the Wasserstein gradient flow of the free energy
functional~$\mathcal F_\alpha$ defined in~\eqref{eq:free-energy}.
\begin{lemma}[Gradient-flow structure for ABP]
  \label{lem:abp-gradient-flow}
  The ABP dynamics~\eqref{eq:ABP_fp} can be written as
\begin{equation}\label{eq:abp-gradient-flow}
\partial_t\psi_t
= 
\nabla\cdot\left(
\psi_t\nabla \left( \frac{\delta \mathcal F_\alpha}{\delta \psi}(\psi_t) \right)\right).
\end{equation}
\end{lemma}
The proof is straightforward, using the
formula~\eqref{eq:delta_free-energy} for the functional derivative of $\mathcal
F_\alpha$ together with~\eqref{eq:func_derivative}.

\subsubsection{A convergence result}\label{sec:ABP_CV_res}

The convergence analysis will use the free energy $\mathcal F_\alpha$
as a Lyapunov function. In view of~\eqref{eq:Falpha_Ent}, this is
equivalent to considering the modified 
entropy
\begin{equation}
E^{\mathrm{ABP}}(t)
:=
\Ent(\psi_t\mid\psi_\infty)
+
\alpha\Ent(\psi_t^1\mid\psi_\infty^1)
\label{eq:modified-entropy}
\end{equation}
which is simply $\mathcal F_\alpha(\psi_t)-\mathcal F_\alpha(\psi_\infty)$. From Lemma~\ref{lem:entropy-decomposition}, this modified entropy $E^{\mathrm{ABP}}(t)$ satisfies
\begin{equation}
E^{\mathrm{ABP}}(t)
=
(1+\alpha)\EM(\psi_t)+\Em(\psi_t).
\label{eq:entropy-decomposition}
\end{equation}

Let us now state our convergence result for~\eqref{eq:ABP_fp}.
\begin{theorem}[Exponential convergence of the ABP dynamics]
\label{thm:exponential-convergence}
Let $\alpha\geq0$, and let $\psi_t$ be a smooth positive solution of
Equation~\eqref{eq:ABP_fp} with unit mass. Under the log-Sobolev inequalities
\eqref{eq:conditional-lsi} and \eqref{eq:marginal-lsi}, and the assumption~\eqref{eq:M-def}, the modified 
entropy~\eqref{eq:modified-entropy}
satisfies
\begin{equation}
\forall t \ge 0, \qquad E^{\mathrm{ABP}}(t)\leq E^{\mathrm{ABP}}(0)e^{-\lambdaopt t}
\label{eq:exp-convergence}
\end{equation}
where
\begin{equation}
\lambdaopt
=
\frac{4(1+\alpha)R_\alpha}{
1+\dfrac{(1+\alpha)R_\alpha}{\rho}
+\dfrac{M^2}{\rho^2}
+\sqrt{
\left(
1-\dfrac{(1+\alpha)R_\alpha}{\rho}
-\dfrac{M^2}{\rho^2}
\right)^2
+\dfrac{4M^2}{\rho^2}
}}
.
\label{eq:lambdaopt}
\end{equation}
In particular,
\begin{equation}
\forall t \ge 0, \qquad \Ent(\psi_t\mid\psi_\infty)
\leq E^{\mathrm{ABP}}(0)e^{-\lambdaopt t},
\label{eq:relative-entropy-convergence}
\end{equation}
so that $\psi_t$ converges exponentially to $\psi_\infty$ in 
entropy.
\end{theorem}

The convergence rate $\lambdaopt$ covers three mechanisms:
\begin{itemize}
  \item Relaxation along the collective variable:
The effective macroscopic relaxation constant is $(1+\alpha)R_\alpha$.
This can be understood as follows. Integrating Equation~\eqref{eq:ABP_fp} in $x_2$ gives
\begin{equation}
\partial_t\psi_t^1
=\partial_1(A_t'\psi_t^1)+(1+\alpha)\partial_{11}\psi_t^1,
\label{eq:abp-marginal}
\end{equation}
where $A_t'=\E(\partial_1V(X_t)\mid X_t^1=\cdot)$.
Thus the factor $1+\alpha$ occurs in the marginal diffusion coefficient.
\item Relaxation orthogonally to the collective variable:
The conditional relaxation in the $x_2$ direction is controlled by the
uniform conditional log-Sobolev constant $\rho$.
\item Coupling between the two directions:
The coupling is measured by
\[
M
=
\|\partial_{12}V\|_\infty.
\]
A nonzero value of $M$ means that the local force in the $x_1$ direction
depends on the orthogonal variable $x_2$. The macroscopic relaxation is then
affected by the time needed for the conditional distribution in $x_2$ to
equilibrate.
\end{itemize}

If $M=0$, one can check that
\begin{equation}
\lambdaopt
=
2\min\left\{(1+\alpha)R_\alpha,\rho\right\}.
\label{eq:uncoupled-rate}
\end{equation}
Thus, in the uncoupled case, this guaranteed entropy-decay rate is
the minimum of the two log-Sobolev estimates. We will further comment on this in Section~\ref{sec:rate-comparison}.


\subsubsection{Proof of Theorem~\ref{thm:exponential-convergence}.}

\paragraph{Dissipation induced by the gradient-flow.}

Let us first rewrite Equation~\eqref{eq:ABP_fp} using a reformulation
of the gradient flow
structure presented in Section~\ref{sec:ABP_GF}.
Introduce
\begin{equation}
r_t(x)
:=
\ln\left(\frac{\psi_t(x)}{\psi_\infty(x)}\right),
\qquad
s_t(x_1)
:=
\ln\left(\frac{\psi_t^1(x_1)}{\psi_\infty^1(x_1)}\right).
\label{eq:r-s-def}
\end{equation}
Then, using~\eqref{eq:delta_free-energy} and~\eqref{eq:abp-gradient-flow}, Equation~\eqref{eq:ABP_fp} can be rewritten as
\begin{equation}
\partial_t\psi_t
=
\nabla\cdot\left(\psi_t\nabla r_t\right)
+
\alpha\,\partial_1
\left(
\psi_t\,\partial_1s_t
\right).
\label{eq:relative-fp}
\end{equation}

Set
\begin{equation}
\DOne(t)
:=
\int_{\T^2}
\left|
\partial_1r_t+\alpha\partial_1s_t
\right|^2
\psi_t\,\dd x,
\label{eq:D1}
\end{equation}
and
\begin{equation}
\DTwo(t)
:=
\int_{\T^2}
\left|
\partial_2r_t
\right|^2
\psi_t\,\dd x.
\label{eq:D2}
\end{equation}
Notice that $\DTwo(t)=D_m(\psi_t)$ (see~\eqref{eq:Dm}).

\begin{lemma}[Entropy dissipation]
\label{lem:entropy-dissipation}
The modified entropy satisfies
\begin{equation}
\frac{\dd}{\dd t}E^{\mathrm{ABP}}(t)
=
-\DOne(t)-\DTwo(t).
\label{eq:entropy-dissipation}
\end{equation}
\end{lemma}

\begin{proof}
Using Equation~\eqref{eq:delta_free-energy}, one has
\begin{equation}
\frac{\delta \mathcal F_\alpha}{\delta \psi} (\psi_t)
=
r_t+\alpha s_t.
\end{equation}
Using the gradient-flow formulation~\eqref{eq:abp-gradient-flow} and integrating by parts therefore gives
\begin{align}
\frac{\dd}{\dd t}E^{\mathrm{ABP}}(t)
&=  \int_{\T^2} \frac{\delta \mathcal
                                       F_\alpha}{\delta \psi} (\psi_t)
                                       \partial_t \psi_t \nonumber \\
&  =
 -
\left\| \partial_1 \frac{\delta \mathcal F_\alpha}{\delta \psi} (\psi_t) \right\|_{L^2(\psi_t)}^2 - \left\| \partial_2 \frac{\delta \mathcal F_\alpha}{\delta \psi} (\psi_t) \right\|_{L^2(\psi_t)}^2.
\end{align}
This yields the result since,
\begin{align*}
    \partial_1 \frac{\delta \mathcal F_\alpha}{\delta \psi} (\psi_t)
    &=\partial_1 r_t+\alpha \partial_1 s_t
\end{align*}
and (since $s_t$ does not depend on $x_2$)
\begin{align*}
    \partial_2 \frac{\delta \mathcal F_\alpha}{\delta \psi} (\psi_t)
    &=\partial_2 r_t.
\end{align*}
\end{proof}

Let us introduce the instantaneous mean force (see~\eqref{eq:instantaneous-mean-force})
$$A_t'(x_1)=\E(\partial_1V(X_t)\mid X_t^1=x_1) = A'[\psi_t](x_1).$$
We have from the preliminary Section~\ref{sec:setting} the following estimates.
\begin{lemma}[log-Sobolev and mean force estimates]
\begin{equation}
\Em(\psi_t)
\leq
\frac{1}{2\rho}D_2(t).
\label{eq:ABP-micro-coercivity}
\end{equation}
\begin{equation}
\EM(\psi_t)
\leq
\frac{1}{2R_\alpha}
\int_{\T}
|\partial_1s_t|^2\psi_t^1\,\dd x_1.
\label{eq:ABP-macro-lsi-applied}
\end{equation}
\begin{equation}
\int_{\T^2}|A'_t-A'|^2\psi_t
\leq
\frac{M^2}{\rho^2}D_2(t).
\label{eq:ABP-mean-force-D2}
\end{equation}
\end{lemma}
\begin{proof}
Equation~\eqref{eq:ABP-micro-coercivity} is simply~\eqref{eq:micro-coercivity} applied to $\psi=\psi_t$. Applying Equation~\eqref{eq:marginal-lsi} to $\eta=\psi_t^1$ yields~\eqref{eq:ABP-macro-lsi-applied}. Finally, Equation~\eqref{eq:ABP-mean-force-D2} is~\eqref{eq:mean-force-D2} applied to $\psi=\psi_t$.
\end{proof}

In view of~\eqref{eq:ABP-micro-coercivity} and
~\eqref{eq:ABP-macro-lsi-applied}, if we are able to bound from above
the macroscopic Fisher information $\int_{\T} |\partial_1 s_t|^2 \psi^1_t \dd x_1$ by a linear combination of
$\DOne$ and $\DTwo$, we will be able to obtain the exponential
convergence of $E^{\mathrm{ABP}}(t)$ to zero in the long-time limit, by Gronwall's lemma. 
A direct computation gives
\begin{equation}
\int_{\T}
\partial_1r_t(x_1,x_2)\,
\psi_t(x_2|x_1)\,\dd x_2
=
\partial_1s_t(x_1)
+
A_t'(x_1)-A'(x_1).
\label{eq:conditional-r-derivative}
\end{equation}
Therefore,
\begin{equation}
\int_{\T}
\left(
\partial_1r_t+\alpha\partial_1s_t
\right)
\psi_t(\cdot|x_1)\,\dd x_2
=
A_t'-A'
+
(1+\alpha)\partial_1s_t.
\label{eq:conditional-D1-drift}
\end{equation}
Multiplying this equation squared by $\psi_t^1$ and integrating over
$x_1 \in \T$, one gets, by Jensen's inequality,
\begin{equation}
\DOne(t)
\geq
\int_{\T}
\left|
A_t'(x_1)-A'(x_1)
+
(1+\alpha)\partial_1s_t(x_1)
\right|^2
\psi_t^1(x_1)\,\dd x_1.
\label{eq:D1-jensen}
\end{equation}
The control of the macroscopic Fisher information $\int_{\T} |\partial_1 s_t|^2 \psi^1_t \dd x_1$ by a linear combination of $D_1$ and $D_2$ will therefore be a consequence of~\eqref{eq:ABP-mean-force-D2}.

We are now in position to prove that the modified entropy $E^{\mathrm{ABP}}$ is controlled by $D_1+D_2$.
\paragraph{Estimate of the coercivity constant.}

\begin{lemma}[Optimized coercivity]
\label{lem:optimized-coercivity}
The entropy is controlled by the dissipation according to
\begin{equation}
E^{\mathrm{ABP}}(t)
\leq
\Aopt
\left(
\DOne(t)+\DTwo(t)
\right),
\label{eq:optimized-coercivity}
\end{equation}
where $\Aopt$ is given by:
\begin{equation}
\Aopt
=
\frac{
1+\dfrac{R_\alpha(1+\alpha)}{\rho}
+\dfrac{M^2}{\rho^2}
+
\sqrt{
\left(
1-\dfrac{R_\alpha(1+\alpha)}{\rho}
-\dfrac{M^2}{\rho^2}
\right)^2
+
\dfrac{4M^2}{\rho^2}
}
}{
4R_\alpha(1+\alpha)
}.
\label{eq:Copt}
\end{equation}
\end{lemma}

\begin{proof}

From Equation~\eqref{eq:D1-jensen} and the triangle inequality in
$L^2(\psi_t^1)$,
\[
(1+\alpha)
\left(
\int_{\T}
|\partial_1s_t|^2\psi_t^1
\right)^{1/2}
\leq
\sqrt{\DOne(t)}
+
\left(
\int_{\T}|A_t'-A'|^2\psi_t^1
\right)^{1/2}.
\]
Thus, using Equation~\eqref{eq:ABP-mean-force-D2},
\begin{equation}
(1+\alpha)
\left(
\int_{\T}
|\partial_1s_t|^2\psi_t^1
\right)^{1/2}
\leq
\sqrt{\DOne(t)}
+
\frac{M}{\rho}\sqrt{\DTwo(t)}.
\label{eq:macro-fisher-control}
\end{equation}

Combining this estimate with Equation~\eqref{eq:ABP-macro-lsi-applied} gives
\begin{equation}
(1+\alpha)\EM(\psi_t)
\leq
\frac{1}{2R_\alpha(1+\alpha)}
\left(
\sqrt{\DOne(t)}
+
\frac{M}{\rho}\sqrt{\DTwo(t)}
\right)^2.
\label{eq:macro-coercivity}
\end{equation}
Together with Equation~\eqref{eq:ABP-micro-coercivity} and~\eqref{eq:entropy-decomposition}, this yields
\begin{equation}
E^{\mathrm{ABP}}(t)
\leq
\frac{1}{2R_\alpha(1+\alpha)}
\left(
\sqrt{\DOne(t)}
+
\frac{M}{\rho}\sqrt{\DTwo(t)}
\right)^2
+
\frac{1}{2\rho}\DTwo(t).
\label{eq:global-coercivity}
\end{equation}

Define
\begin{equation}
u(t)
:=
\begin{pmatrix}
\sqrt{\DOne(t)}\\[0.3em]
\sqrt{\DTwo(t)}
\end{pmatrix}.
\label{eq:u-def}
\end{equation}
The right-hand side of Equation~\eqref{eq:global-coercivity} is the quadratic form
\[
u(t)^\top P_\alpha^{\mathrm{ABP}} u(t),
\]
where
\begin{equation}
P_\alpha^{\mathrm{ABP}}=
\begin{pmatrix}
\dfrac{1}{2(1+\alpha)R_\alpha}
&
\dfrac{M}{2(1+\alpha)R_\alpha\rho}
\\[1.2em]
\dfrac{M}{2(1+\alpha)R_\alpha\rho}
&
\dfrac{M^2}{2(1+\alpha)R_\alpha\rho^2}
+
\dfrac{1}{2\rho}
\end{pmatrix}.
\label{eq:Qalpha}
\end{equation}
The smallest constant $\Aopt$ bounding this quadratic form by
$\Aopt\,|u|^2$ for every $u$ in the nonnegative quadrant is the
largest eigenvalue of $P_\alpha^{\mathrm{ABP}}$ (since the associated
maximizing eigenvector can be chosen in that quadrant). One can check
that this largest eigenvalue is indeed $\Aopt$ as defined
in~\eqref{eq:Copt}. This concludes the proof of
Equation~\eqref{eq:optimized-coercivity}.
\end{proof}

\paragraph{Conclusion of the proof.}

Combining Lemmas~\ref{lem:entropy-dissipation} and
\ref{lem:optimized-coercivity} gives
\begin{equation}
\label{eq:dissipation-inequality-abp}
\frac{\dd}{\dd t}E^{\mathrm{ABP}}(t)
\leq
-\frac{1}{\Aopt}E^{\mathrm{ABP}}(t).
\end{equation}

The reciprocal of Equation~\eqref{eq:Copt} is precisely the rate
$\lambdaopt$ stated in Equation~\eqref{eq:lambdaopt}. Gronwall's lemma gives
Equation~\eqref{eq:exp-convergence}; Equation~\eqref{eq:entropy-decomposition}
then implies Equation~\eqref{eq:relative-entropy-convergence}. This proves
Theorem~\ref{thm:exponential-convergence}.


\subsection{Convergence of the Adaptive Biasing Force Method}\label{sec:ABF_CV}

Let us now consider the partially biased ABF dynamics~\eqref{eq:ABF}. In our specific
setting, it writes (using in particular the fact that the local mean
force~\eqref{eq:f} is simply $f=\partial_1 V$):
  \begin{equation}\label{eq:ABF_2d}
    \left\{
      \begin{aligned}
        \dd X^1_t & = - \partial_1 V(X^1_t,X^2_t) \dd t +
        \frac{\alpha}{1+\alpha} A_t'(X^1_t)  \dd t + \sqrt{2}
        \dd W^1_t ,\\
        \dd X^2_t & = - \partial_2 V(X^1_t,X^2_t) \dd t + \sqrt{2}
        \dd W^2_t ,\\
        A_t'(x_1) & = \E(\partial_1 V (X^1_t,X^2_t) | X^1_t=x_1).
      \end{aligned}
      \right.
    \end{equation}
Let us denote $\psi_t(x_1,x_2)$ the probability density of
$X_t=(X^1_t,X^2_t)$. Let us recall the notation for the marginal and
the conditional densities, already used in the previous section:
\begin{equation}
\psi^1_t(x_1)
:=
\int_{\T}\psi_t(x_1,x_2)\,\dd x_2,
\qquad
\psi_t(x_2|x_1)
:=
\frac{\psi_t(x_1,x_2)}{\psi^1_t(x_1)}.
\label{eq:abf-marginal-conditional}
\end{equation}

The nonlinear Fokker--Planck equation associated with the ABF dynamics~\eqref{eq:ABF_2d} is thus:
\begin{equation}
  \left\{
    \begin{aligned}
      \partial_t\psi_t
&=
\nabla\cdot\left(\psi_t\nabla V+\nabla\psi_t\right)
-
\frac{\alpha}{1+\alpha}\,
\partial_1\left(A_t'\psi_t\right).\\
A_t'(x_1)& =\int_{\T}
\partial_1V(x_1,x_2)\psi_t(x_2|x_1)\,\dd x_2.
\end{aligned}
\right.
\label{eq:abf-dynamics}
\end{equation}
One can check that the measure $\psi_\infty$ defined by
Equation~\eqref{eq:stationary} is indeed a stationary state
for~\eqref{eq:abf-dynamics}, with $A_\infty'(x_1) =\int_{\T}
\partial_1V(x_1,x_2)\psi_\infty(x_2|x_1)\,\dd x_2=A'(x_1)$ (see~\eqref{eq:pmf-derivative}).
 The objective of this section is to prove
 and quantify the convergence of $\psi_t$ to $\psi_\infty$.

 \subsubsection{Gradient flow structure}

 The partially biased ABF dynamics admits a formal gradient-flow
representation for the same free energy $\mathcal F_\alpha$ as ABP.
The mobility is different. 


To define the mobility, we need to introduce a conditional projection operator $\Pi$. Recall the notation $\psi^1(x_1)$ and $\psi(x_2|x_1)$ for the
 marginal and conditional probability associated with a smooth
 positive probability density $\psi$ on $\T^2$ (see~\eqref{eq:abf-marginal-conditional}).
Define the conditional projection associated with $\psi$ by: for any smooth function $f:\T^2
\to \R$,
\begin{equation}
(\Pi[\psi] f)(x_1)
:=
\int_{\T}f(x_1,x_2)\psi(x_2|x_1)\,\dd x_2,
\label{eq:abf-conditional-projection}
\end{equation}
where the result is viewed as a function on $\T^2$ that is constant in
$x_2$. The operator $\Pi[\psi]$ is the orthogonal projection in
$L^2(\psi)$ onto functions that depend only on $x_1$. In particular,
if $f$ only depends on $x_1$, $\Pi[\psi] f=f$.

\begin{lemma}[Nonlocal gradient-flow structure for ABF]
\label{lem:abf-gradient-flow}
The partially biased ABF
dynamics~\eqref{eq:abf-dynamics} can be written as
\begin{equation}
\partial_t\psi_t
=
\partial_1\left[
\psi_t
\left(I-\frac{\alpha}{1+\alpha}\Pi[\psi_t]\right)
\partial_1
\frac{\delta\mathcal F_\alpha}{\delta\psi}(\psi_t)
\right]
+
\partial_2\left[
\psi_t\partial_2
\frac{\delta\mathcal F_\alpha}{\delta\psi}(\psi_t)
\right].
\label{eq:abf-gradient-flow}
\end{equation}
\end{lemma}
Thus, at the level of smooth densities, Equation~\eqref{eq:abf-dynamics}
has the Onsager gradient-flow representation of
$\mathcal F_\alpha$ for the state-dependent Onsager mobility that acts as
$I-\frac{\alpha}{1+\alpha}\Pi[\psi_t]$ in the collective-variable direction
and as the identity in the orthogonal direction.
Moreover, for any probability density $\psi$,
\begin{equation}
I-\frac{\alpha}{1+\alpha}\Pi[\psi]
=
(I-\Pi[\psi])+\frac{1}{1+\alpha}\Pi[\psi]
\geq
\frac{1}{1+\alpha}I,
\label{eq:abf-mobility-coercivity}
\end{equation}
the inequality being understood in the quadratic-form sense on $L^2(\psi)$.
This lower bound ensures that the mobility is positive definite at
finite $\alpha$. Together with self-adjointness, it makes the
free energy dissipation nonnegative (see Lemma~\ref{lem:abf-entropy-dissipation} below).

Let us now prove Lemma~\ref{lem:abf-gradient-flow}.
\begin{proof}
For every smooth positive $\psi$,
\begin{equation}
\Pi[\psi](\partial_1\ln\psi)
=
\partial_1\ln\psi^1.
\label{eq:abf-projected-score}
\end{equation}
Consequently  (recall Equation~\eqref{eq:delta_free-energy} for the
functional derivative of $\mathcal F_\alpha$),
\[
\Pi[\psi]\left(
\partial_1\frac{\delta\mathcal F_\alpha}{\delta\psi}(\psi)
\right)
=
A'[\psi]
+(1+\alpha)\partial_1\ln\psi^1,
\]
where
\[
A'[\psi](x_1)
:=
\int_{\T}\partial_1V(x_1,x_2)\psi(x_2|x_1)\,\dd x_2.
\]
One thus obtains:
\begin{align*}
\left(I-\frac{\alpha}{1+\alpha}\Pi[\psi]\right)
\partial_1\frac{\delta\mathcal F_\alpha}{\delta\psi}(\psi)
&=
\partial_1V+\partial_1\ln\psi
-\frac{\alpha}{1+\alpha}A'[\psi],
\\
\partial_2\frac{\delta\mathcal F_\alpha}{\delta\psi}(\psi)
&=
\partial_2V+\partial_2\ln\psi.
\end{align*}
Substitution in Equation~\eqref{eq:abf-gradient-flow} gives precisely
Equation~\eqref{eq:abf-dynamics}.
\end{proof}


\begin{remark}[The fully biased ABF dynamics]
\label{rem:full-bias-limit}
As $\alpha\to\infty$, the longitudinal mobility tends to
$I-\Pi[\psi_t]$, which vanishes on functions of $x_1$ alone.
At the same time $\mathcal F_\alpha$ contains the diverging coefficient
$\alpha\int\psi^1\ln\psi^1$. Dividing $\mathcal F_\alpha(\psi_t)-\mathcal F_\alpha(\psi_\infty)$ by $1+\alpha$ yields
$E_M+E_m/(1+\alpha)$, which loses control of $E_m$.
Consequently these formulas do not give a nondegenerate limiting
gradient-flow structure for fully biased ABF.
How to find an explicit Wasserstein
gradient-flow representation for fully biased ABF remains unclear, see \cite[Section~2.3]{LelievreLinMonmarche2026}.
\end{remark}

\subsubsection{A convergence result}

As for the ABP dynamics, since the ABF dynamics can be seen as a
gradient flow for the free energy $\mathcal F_\alpha$, it is natural
to use it as a Lyapunov function to study the long-time behavior of the
dynamics. Let us recall (see~\eqref{eq:Falpha_Ent} and~\eqref{eq:entropy-chain-rule}) that
\begin{align*}
  \mathcal F_\alpha(\psi_t)
  &= \Ent(\psi_t\mid\psi_\infty)
+
    \alpha\Ent(\psi_t^1\mid\psi_\infty^1) -(1+\alpha) \ln Z_\alpha \\
  &= E_m(\psi_t) 
+
 (1+\alpha) E_M(\psi_t) -(1+\alpha) \ln Z_\alpha,
\end{align*}
where we use the notation introduced in Equations~\eqref{eq:macro-entropy} and~\eqref{eq:micro-entropy}.
We will use in this section the modified  entropy
\begin{equation}
E^{\mathrm{ABF}}(t)
:=
E_M(\psi_t)+\frac{1}{1+\alpha}E_m(\psi_t)
\label{eq:modified-entropy_ABF}
\end{equation}
which is nothing but $\displaystyle \frac{\mathcal F_\alpha(\psi_t) - \mathcal F_\alpha(\psi_\infty)}{1+\alpha}$.
Let us now state the convergence result for the ABF dynamics~\eqref{eq:abf-dynamics}.

\begin{theorem}[Exponential convergence of the ABF dynamics]
\label{thm:abf-exponential-convergence}
Let $\alpha\geq0$, and let $\psi_t$ be a smooth positive solution of
Equation~\eqref{eq:abf-dynamics} with unit mass. Under the log-Sobolev inequalities~\eqref{eq:conditional-lsi} and
\eqref{eq:marginal-lsi}, and the assumption~\eqref{eq:M-def},
\begin{equation}
\forall t \ge 0, \qquad E^{\mathrm{ABF}}(t)
\leq
e^{-\lambda_\alpha^{\mathrm{ABF}}t}
E^{\mathrm{ABF}}(0)
\label{eq:abf-weighted-convergence}
\end{equation}
where
\begin{equation}
\lambda_\alpha^{\mathrm{ABF}}
:=
\frac{4}{
T_\alpha^{\mathrm{ABF}}
+
\sqrt{
\left(T_\alpha^{\mathrm{ABF}}\right)^2
-
\dfrac{4}{\rho R_\alpha}
}
}
>0,
\label{eq:abf-rate-def}
\end{equation}
with
\begin{equation}
T_\alpha^{\mathrm{ABF}}
:=
\frac{1}{\rho}
+
\frac{
  1}{R_\alpha}
+ \frac{M^2}{R_\alpha (1+\alpha)\rho^2}.
\label{eq:abf-trace}
\end{equation}
In particular
\begin{equation}
\forall t \ge 0, \qquad  \Ent\left(\psi_t\mid\psi_\infty\right)
\leq
(1+\alpha)
e^{-\lambda_\alpha^{\mathrm{ABF}}t}
\Ent\left(\psi_0\mid\psi_\infty\right).
\label{eq:abf-full-entropy-convergence}
\end{equation}
\end{theorem}

As for the ABP dynamics, the convergence rate $\lambda_\alpha^{\mathrm{ABF}}$ covers the three
mechanisms already discussed in Section~\ref{sec:ABP_CV_res}:
relaxation along the collective variable (controlled by $R_\alpha$),
relaxation orthogonally to the collective variable (controlled by
$\rho$) and coupling between these two directions (controlled by $M$).

If $M=0$, one can check that 
$$\lambda^{\mathrm{ABF}}_\alpha= 2 \min \left\{
  R_\alpha,\rho\right\}.$$
In comparison with the ABP dynamics, see~\eqref{eq:uncoupled-rate}, we obtain the same limitation for the rate,
except that the macroscopic rate is here $R_\alpha$ and not
$(1+\alpha) R_\alpha$. One way to understand this is by integrating in
$x_2$ the ABF dynamics~\eqref{eq:abf-dynamics}, which gives the marginal equation:
\begin{equation}
\partial_t\psi_t^1
=\frac1{1+\alpha}\partial_1(A_t'\psi_t^1)
+\partial_{11}\psi_t^1.
\label{eq:abf-marginal}
\end{equation}
Compared with~\eqref{eq:abp-marginal}, the diffusion coefficient in the collective
variable is 1, and not $(1+\alpha)$. We will further comment on this in Section~\ref{sec:rate-comparison}.


\subsubsection{Proof of Theorem~\ref{thm:abf-exponential-convergence}}

\paragraph{Dissipation induced by the gradient-flow metric.}

The first step of the proof is to compute the time derivative of
$E^{\mathrm{ABF}}(t)$, which is nonpositive thanks to the gradient flow structure.
Define
\begin{equation}
s_t(x_1)
:=
\ln\left(\frac{\psi^1_t(x_1)}{\psi^1_\infty(x_1)}\right),
\qquad
h_t(x_1,x_2)
:=
\ln\left(\frac{\psi_t(x_2|x_1)}{\psi_\infty(x_2 | x_1)}\right),
\label{eq:abf-s-h}
\end{equation}
\begin{align}
D_1(t)
&:=
\int_{\T}
\left|\partial_1s_t+\frac{1}{1+\alpha}(A_t'-A')\right|^2 \psi^1_t\,\dd x_1,
\label{eq:abf-Jalpha}\\
 D_2(t)
&:=
\int_{\T^2}|\partial_2h_t|^2\psi_t\,\dd x,
\label{eq:abf-micro-fisher}\\
D_3(t)
&:= \|(I-\Pi[\psi_t])\partial_1h_t\|_{L^2(\psi_t)}^2 =
\int_{\T}
\operatorname{Var}_{\psi_t(\cdot|x_1)}(\partial_1h_t)
\psi^1_t\,\dd x_1.
\label{eq:abf-conditional-variance}
\end{align}
Notice that $\DTwo(t)=D_m(\psi_t)$ (see~\eqref{eq:Dm}).

\begin{lemma}[Entropy dissipation]
\label{lem:abf-entropy-dissipation}
For $\psi_t$ satisfying Equation~\eqref{eq:abf-dynamics},
\begin{equation}
\frac{\dd}{\dd t}E^{\mathrm{ABF}}(t)
=
-D_1(t)
-\frac{1}{1+\alpha}D_2(t)
-\frac{1}{1+\alpha}D_3(t).
\label{eq:abf-exact-dissipation}
\end{equation}
\end{lemma}

\begin{proof}
Using Equation~\eqref{eq:delta_free-energy}, one can check that
\begin{equation}
\frac{\delta \mathcal F_\alpha}{\delta \psi} (\psi_t)
=
h_t+(1+\alpha)s_t.
\label{eq:abf-relative-first-variation}
\end{equation}
Using~\eqref{eq:func_derivative}, the gradient-flow formulation~\eqref{eq:abf-gradient-flow} and integrating by parts therefore gives
\begin{align}
\frac{\dd}{\dd t}E^{\mathrm{ABF}}(t)
&= \frac{1}{1+\alpha} \int_{\T^2} \frac{\delta \mathcal
                                       F_\alpha}{\delta \psi} (\psi_t)
                                       \partial_t \psi_t \nonumber \\
&  =
-\frac{1}{1+\alpha}
\left\langle
\partial_1 \frac{\delta \mathcal F_\alpha}{\delta \psi} (\psi_t)
,
\left(I-\frac{\alpha}{1+\alpha}\Pi[\psi_t]\right)
\partial_1 \frac{\delta \mathcal F_\alpha}{\delta \psi} (\psi_t)
\right\rangle_{L^2(\psi_t)} \nonumber \\
&\quad -\frac{1}{1+\alpha}
\left\|\partial_2 \frac{\delta \mathcal F_\alpha}{\delta \psi} (\psi_t) \right\|_{L^2(\psi_t)}^2.
\label{eq:abf-gradient-dissipation}
\end{align}

Now,
\[
\partial_1 \frac{\delta \mathcal F_\alpha}{\delta \psi} (\psi_t)=\partial_1h_t+(1+\alpha)\partial_1s_t,
\qquad
\Pi[\psi_t]\partial_1 \frac{\delta \mathcal F_\alpha}{\delta \psi} (\psi_t)
=
(A_t'-A')+(1+\alpha)\partial_1s_t.
\]
Indeed, the conditional mean of $\partial_1h_t$ is
\begin{equation}
\Pi[\psi_t]\partial_1h_t
=
(A_t'-A')
\label{eq:abf-conditional-mean-chi}
\end{equation}
since the conditional mean of $\partial_1\ln \psi_t(\cdot|x_1)$ vanishes, while
$\partial_1\ln\psi_\infty(\cdot | x_1)=-\partial_1V+A'$.

Since
$I-\frac{\alpha}{1+\alpha}\Pi[\psi_t]
=(I-\Pi[\psi_t])+\frac{1}{1+\alpha}\Pi[\psi_t]$
and the two projections are orthogonal for the $L^2(\psi_t)$ scalar product,
\begin{align*}
&\frac{1}{1+\alpha}
\left\langle
\partial_1 \frac{\delta \mathcal F_\alpha}{\delta \psi} (\psi_t),
\left(I-\frac{\alpha}{1+\alpha}\Pi[\psi_t]\right)
\partial_1 \frac{\delta \mathcal F_\alpha}{\delta \psi} (\psi_t)
\right\rangle_{L^2(\psi_t)}\\
&=
\frac{1}{1+\alpha}
\|(I-\Pi[\psi_t])\partial_1h_t\|_{L^2(\psi_t)}^2
+
\frac{1}{(1+\alpha)^2}
\left\|
(A_t'-A')+(1+\alpha)\partial_1s_t
\right\|_{L^2(\psi^1_t)}^2
\\
&=
\frac{1}{1+\alpha}D_3(t)
+D_1(t).
\end{align*}
Finally, $\partial_2 \frac{\delta \mathcal F_\alpha}{\delta \psi} (\psi_t)=\partial_2h_t$. Substitution in
Equation~\eqref{eq:abf-gradient-dissipation} proves
Equation~\eqref{eq:abf-exact-dissipation}.
\end{proof}

We have from the preliminary Section~\ref{sec:setting} the following estimates.
\begin{lemma}[Log-Sobolev and mean-force estimates]
\label{lem:abf-micro-macro-coercivity}
Under Assumptions~\eqref{eq:conditional-lsi} and
\eqref{eq:marginal-lsi},
\begin{align}
E_m(\psi_t)
&\leq
\frac{1}{2\rho}D_2(t),
\label{eq:abf-micro-coercivity}\\
E_M(\psi_t)
&\leq
\frac{1}{2R_\alpha}
\int_{\T}|\partial_1s_t|^2\psi^1_t\,\dd x_1,
\label{eq:abf-macro-coercivity}\\
\int_{\T^2}|(A_t'-A')|^2\psi_t\,\dd x
&\leq
 \frac{M^2}{\rho^2} D_2(t).
\label{eq:abf-mean-force-coercivity}
\end{align}
\end{lemma}

\begin{proof}
Integrating the conditional log-Sobolev inequality
\eqref{eq:conditional-lsi} (applied with $q=\psi_t(\cdot|x_1)$) against $\psi^1_t(x_1)\,\dd x_1$ proves
Equation~\eqref{eq:abf-micro-coercivity}. Applying
Equation~\eqref{eq:marginal-lsi} to $\eta=\psi^1_t$ proves
Equation~\eqref{eq:abf-macro-coercivity}. The last estimate is~\eqref{eq:mean-force-D2} applied to $\psi=\psi_t$.
\end{proof}

\paragraph{Estimate of the coercivity constant.}

\begin{lemma}[Optimized weighted coercivity]
\label{lem:abf-optimized-coercivity}
The weighted entropy satisfies
\begin{equation}
E^{\mathrm{ABF}}(t)
\leq
C_{\alpha}^{\mathrm{ABF}}
\left[
D_1(t)
+\frac{1}{1+\alpha}D_2(t)
\right].
\label{eq:abf-optimized-coercivity}
\end{equation}
where
\begin{equation}
  C_{\alpha}^{\mathrm{ABF}}=\frac14
\left(
T_\alpha^{\mathrm{ABF}}
+
\sqrt{
\left(T_\alpha^{\mathrm{ABF}}\right)^2
-
\frac{4}{\rho R_\alpha}
}
\right)
\label{eq:abf-largest-eigenvalue}
\end{equation}
with $T_\alpha^{\mathrm{ABF}}$ defined by~\eqref{eq:abf-trace}.
\end{lemma}

\begin{proof}

The triangle inequality and
Equation~\eqref{eq:abf-mean-force-coercivity} yield
\begin{align}
\left(
\int_{\T}|\partial_1s_t|^2\psi^1_t\,\dd x_1
\right)^{1/2}
&\leq
\sqrt{D_1(t)}
+
\frac{1}{1+\alpha}
\left(
\int_{\T}|(A_t'-A')|^2\psi^1_t\,\dd x_1
\right)^{1/2}
\nonumber\\
&\leq
\sqrt{D_1(t)}
+
\frac{M}{\rho(1+\alpha)}\sqrt{D_2(t)}.
\label{eq:abf-g-control}
\end{align}
Combining Equations~\eqref{eq:abf-micro-coercivity},
\eqref{eq:abf-macro-coercivity}, and \eqref{eq:abf-g-control} gives
\begin{equation}
E^{\mathrm{ABF}}(t)
\leq
\frac{
\left(
\sqrt{D_1(t)}
+\dfrac{M}{\rho(1+\alpha)}\sqrt{D_2(t)}
\right)^2
}{2R_\alpha}
+
\frac{D_2(t)}{2(1+\alpha)\rho}.
\label{eq:abf-global-coercivity}
\end{equation}
Set
\begin{equation}
u(t)
:=
\begin{pmatrix}
  \sqrt{D_1(t)}
  \\[0.8em]
  \displaystyle\sqrt{\frac{1}{1+\alpha}D_2(t)}
\end{pmatrix}.
\label{eq:u-def-bis}
\end{equation}
The right-hand side of Equation~\eqref{eq:abf-global-coercivity} is
the quadratic form
\[
u(t)^\top P_\alpha^{\mathrm{ABF}} u(t),
\]
where
\begin{equation}
P_\alpha^{\mathrm{ABF}}
:=
\begin{pmatrix}
\dfrac{1}{2R_\alpha}
&
\dfrac{M}{ 2\rho \sqrt{1+\alpha}\,R_\alpha}
\\[1.2em]
\dfrac{M}{2\rho\sqrt{1+\alpha}\,R_\alpha}
&
\dfrac{1}{2\rho}
+\dfrac{M^2}{2\rho^2(1+\alpha)R_\alpha}
\end{pmatrix}.
\label{eq:abf-Palpha}
\end{equation}
The smallest constant bounding this quadratic form by
$C_\alpha^{\mathrm{ABF}}|u|^2$ for every $u$ in the nonnegative quadrant is the largest eigenvalue of
$P_\alpha^{\mathrm{ABF}}$ (since the associated
maximizing eigenvector can be chosen in that quadrant).
Since the trace of
$P_\alpha^{\mathrm{ABF}}$ is $\frac{T_\alpha^{\mathrm{ABF}}}{2}$ and its
determinant is $\frac{1}{4\rho R_\alpha}$, its largest
eigenvalue is indeed $C_\alpha^{\mathrm{ABF}}$ defined
by~\eqref{eq:abf-largest-eigenvalue}.
Notice in particular that
$$(T_\alpha^{\mathrm{ABF}})^2 \ge \left(
  \frac{1}{\rho}+\frac{1}{R_\alpha}\right)^2 \ge \frac{4}{\rho
  R_\alpha}$$ so that the square root
in~\eqref{eq:abf-largest-eigenvalue} is well defined in $\R$.
This proves
Equation~\eqref{eq:abf-optimized-coercivity}. 
\end{proof}

\paragraph{Conclusion of the proof.}

Combining Lemmas~\ref{lem:abf-entropy-dissipation} and
\ref{lem:abf-optimized-coercivity}, and discarding the nonnegative variance
term $D_3$, gives (see~\eqref{eq:abf-rate-def} for the definition of $\lambda_\alpha^{\mathrm{ABF}}$)
\begin{equation}
\label{eq:dissipation-inequality-ABF}
\frac{\dd}{\dd t}E^{\mathrm{ABF}}(t)
\leq
-D_1(t)
-\frac{1}{1+\alpha}D_2(t)
\leq
-\frac{1}{C_\alpha^{\mathrm{ABF}}}
E^{\mathrm{ABF}}(t)=  -\lambda_\alpha^{\mathrm{ABF}} E^{\mathrm{ABF}}(t).
\end{equation}
Gronwall's lemma proves Equation~\eqref{eq:abf-weighted-convergence}.
Finally, using the inequalities:
$$\frac{1}{1+\alpha}
\Ent\left(\psi_t\mid\psi_\infty\right)
\leq
E^{\mathrm{ABF}}(t)
\leq
\Ent\left(\psi_t\mid\psi_\infty\right).
$$
at times $0$
and $t$ gives Equation~\eqref{eq:abf-full-entropy-convergence}. This
proves Theorem~\ref{thm:abf-exponential-convergence}.

\subsection{Comparison of the convergences of the ABP and ABF dynamics}
\label{sec:rate-comparison}

We compare in this section the convergence rates of the ABP and ABF dynamics.
In Theorems~\ref{thm:exponential-convergence} and~\ref{thm:abf-exponential-convergence}, we showed that the free energy gap~$\mathcal F_\alpha(\psi_t)-\mathcal F_\alpha(\psi_\infty)$ decays exponentially in time, with explicit rates~$\lambda_\alpha^{\rm ABP},\lambda_\alpha^{\rm ABF}$, which are quantitative in terms of~$\alpha,R_\alpha,\rho,M$.

However, these rates are only lower bounds on the optimal rates of free energy dissipation along the ABP and ABF dynamics. Using the gradient flow structure shared by the two dynamics (see Equations~\eqref{eq:abf-gradient-flow} and~\eqref{eq:abp-gradient-flow}), we first obtain a comparison result regarding the optimal free energy dissipation rates.

\begin{proposition}[Pointwise comparisons of the free energy dissipation]
\label{prop:compare_dissipations}
 Let~$\psi_t^{\rm ABP}$ and~$\psi_t^{\rm ABF}$ denote solutions to the ABP and ABF probability flows~\eqref{eq:ABP_fp} and~\eqref{eq:abf-dynamics}, starting from a common positive density~$\psi_0^{\rm ABP}=\psi_0^{\rm ABF}=\psi_0 \in \mathcal C^{\infty}(\T^2)$. Then, 
    \begin{equation}
    \label{eq:pointwise-dissipation-comparison}
    (1+\alpha)\left.\frac{\dd}{\dd t}\mathcal F_\alpha(\psi_t^{\rm ABF})\right|_{t=0} \leq \left.\frac{\dd}{\dd t}\mathcal F_\alpha(\psi_t^{\rm ABP})\right|_{t=0} \le \left.\frac{\dd}{\dd t}\mathcal F_\alpha(\psi_t^{\rm ABF})\right|_{t=0}.\end{equation}
\end{proposition}
\begin{proof}
    The proof is straightforward: substituting the gradient flow formulations~\eqref{eq:abp-gradient-flow},~\eqref{eq:abf-gradient-flow} into~\eqref{eq:func_derivative} and integrating by parts, we get for the upper bound:
    \begin{equation}
\label{eq:gradient-comparison}
\begin{aligned}
    \left.\frac{\dd}{\dd t}\mathcal F_\alpha(\psi_t^{\rm ABF})\right|_{t=0}-\left.\frac{\dd}{\dd t}\mathcal F_\alpha(\psi_t^{\rm ABP})\right|_{t=0} &= \frac{\alpha}{\alpha+1}\int_{\T^2}\partial_1\frac{\delta \mathcal F_\alpha}{\delta \psi}(\psi_0)\left(\Pi[\psi_0]\partial_1\frac{\delta \mathcal F_\alpha}{\delta \psi}(\psi_0)\right)\psi_0 \\
    &= \frac{\alpha}{\alpha+1}\left\|\Pi[\psi_0]\partial_1\frac{\delta \mathcal F_\alpha}{\delta\psi}(\psi_0)\right\|^2_{L^2(\psi_0)}\geq 0,
\end{aligned}
\end{equation}
using the fact that~$\Pi[\psi_0]$ is an~$L^2(\psi_0)$-orthogonal projector in the last line.

For the lower bound, we write with a similar computation
\begin{equation}    
\begin{aligned}
    &\left.\frac{\dd}{\dd t}\mathcal F_\alpha(\psi_t^{\rm ABP})\right|_{t=0}-(1+\alpha)\left.\frac{\dd}{\dd t}\mathcal F_\alpha(\psi_t^{\rm ABF})\right|_{t=0}\\
    &\qquad =\alpha\left\|\nabla\frac{\delta\mathcal F_\alpha}{\delta\psi}(\psi_0)\right\|^2_{L^2(\psi_0)}-\alpha\left\|\Pi[\psi_0]\partial_1\frac{\delta \mathcal F_\alpha}{\delta\psi}(\psi_0)\right\|^2_{L^2(\psi_0)} \\
    &\qquad= \alpha\left(\left\|\partial_2\frac{\delta \mathcal F_\alpha}{\delta\psi}(\psi_0)\right\|^2_{L^2(\psi_0)}+\left\|(I-\Pi[\psi_0])\partial_1\frac{\delta \mathcal F_\alpha}{\delta\psi}(\psi_0)\right\|^2_{L^2(\psi_0)}\right)\geq 0,
\end{aligned}
\end{equation}
using again the~$L^2(\psi_0)$-orthogonality of the projector~$\Pi[\psi_0]$.
\end{proof}
This pointwise-in-time result does not provide a global-in-time comparison of the free energy along the two dynamics, as the ABF and ABP flows generically separate at positive times~$t>0$. We can nevertheless deduce from Proposition~\ref{prop:compare_dissipations} a comparison of the rate of free energy dissipation.

For the ABP dynamics, Equation~\eqref{eq:dissipation-inequality-abp} can be rewritten as
\begin{equation}
\label{eq:ABP-dissipation_inequality}
\left.\frac{\dd}{\dd t}\left(\mathcal F_{\alpha}(\psi^{\rm ABP}_t) - \mathcal F_\alpha(\psi_\infty)\right)\right|_{t=0,\psi_0^{\rm ABP}=\psi_0}  \leq -\lambdaopt \left(\mathcal F_{\alpha}(\psi_0) - \mathcal F_\alpha(\psi_\infty)\right).
\end{equation}
Likewise, for the ABF dynamics, Equation~\eqref{eq:dissipation-inequality-ABF} can be rewritten as
    \begin{equation}
\label{eq:ABF-dissipation_inequality}
\left.\frac{\dd}{\dd t}\left(\mathcal F_{\alpha}(\psi^{\rm ABF}_t) - \mathcal F_\alpha(\psi_\infty)\right)\right|_{t=0,\psi_0^{\rm ABF}=\psi_0}  \leq -\lambda_\alpha^{\mathrm{ABF}} \left(\mathcal F_{\alpha}(\psi_0) - \mathcal F_\alpha(\psi_\infty)\right).
\end{equation}

Therefore, Proposition~\ref{prop:compare_dissipations} together with Theorem~\ref{thm:abf-exponential-convergence} imply that Theorem~\ref{thm:exponential-convergence} holds with the substitution~$\lambda_\alpha^{\rm ABP}\leftarrow \lambda_\alpha^{\rm ABF}$ (this is also implied more directly by the fact that~$\lambda_\alpha^{\rm ABF}\leq\lambda_\alpha^{\rm ABP}$, see Proposition~\ref{prop:rate-comparison} below). Moreover, Proposition~\ref{prop:compare_dissipations} together with Theorem~\ref{thm:exponential-convergence} implies that Theorem~\ref{thm:abf-exponential-convergence} holds with the substitution~$\lambda_\alpha^{\rm ABF}\leftarrow \lambda_\alpha^{\rm ABP}/(1+\alpha)$.

Importantly, the same argument applies if one replaces~$\lambda_\alpha^{\rm ABF}$ and~$\lambda_\alpha^{\rm ABP}$ by some sharper rate estimates than those derived in the proofs of Theorems~\ref{thm:abf-exponential-convergence} and~\ref{thm:exponential-convergence}. Let us introduce ``optimal'' rates of convergence
\begin{equation}
\label{eq:optimal-rate-abx}
    \Lambda_{\alpha}^{\mathrm{ABX}}=\inf_{\psi_0} \frac{-\left.\frac{\dd}{\dd t}\left(\mathcal F_{\alpha}(\psi^{\rm ABX}_t) - \mathcal F_\alpha(\psi_\infty)\right)\right|_{t=0,\psi_0^{\rm ABX}=\psi_0}}{\mathcal F_{\alpha}(\psi_0) - \mathcal F_\alpha(\psi_\infty)},
\end{equation}
where~``$\rm ABX$'' stands for either~$\rm ABP$ or~$\rm ABF$, and where the infimum is taken over smooth initial densities such that $\psi_0 \neq \psi_\infty$. The free energy dissipation estimates~\eqref{eq:dissipation-inequality-abp} and~\eqref{eq:dissipation-inequality-ABF} express quantitative lower bounds~$\Lambda_\alpha^{\rm ABX}\geq \lambda_\alpha^{\rm ABX}$, hence under the assumptions~\eqref{eq:conditional-lsi},~\eqref{eq:marginal-lsi} and~\eqref{eq:M-def}, we have~$\Lambda_\alpha^{\rm ABX}>0$. Besides, as a consequence of Proposition~\ref{prop:compare_dissipations}, we  obtain the following optimal comparison result.
\begin{corollary}[Comparison of the optimal decay rates]
    \label{cor:optimal-rate-comparison}
    For any~$\alpha\geq 0$ and under the assumptions of Theorems~\ref{thm:exponential-convergence} and~\ref{thm:abf-exponential-convergence}, it holds that
    \begin{equation}
        1\leq \Lambda_\alpha^{\rm ABP}/\Lambda_\alpha^{\rm ABF}\leq 1+\alpha.
    \end{equation}
\end{corollary}
\begin{proof}
The result follows from substituting the estimate~\eqref{eq:pointwise-dissipation-comparison} into the definition~\eqref{eq:optimal-rate-abx} of the optimal rates.
\end{proof}
Corollary~\ref{cor:optimal-rate-comparison} is a qualitative result, since it gives no information on the behavior of~$\Lambda_\alpha^{\rm ABP}$ and~$\Lambda_\alpha^{\rm ABF}$ in terms of $\alpha,R_\alpha,\rho$ and~$M$. To get a heuristic description of this behavior, let us finally study the asymptotics of our lower bounds~$\lambda_\alpha^{\rm ABP}$ and~$\lambda_\alpha^{\rm ABF}$ as functions of these parameters.

\begin{proposition}[Comparison of the optimized entropy-decay estimates]
\label{prop:rate-comparison}
For every $\alpha\geq0$, $R_\alpha>0$, $\rho>0$, and $M\geq0$, the bounds in
Theorems~\ref{thm:exponential-convergence} and~\ref{thm:abf-exponential-convergence} satisfy
\begin{equation}
\lambdaopt\geq \lambda_\alpha^{\mathrm{ABF}}.
\label{eq:full-rate-comparison}
\end{equation}
Moreover, the following asymptotics hold.

\begin{enumerate}
\item[i)]{If $\alpha$, $R_\alpha$, and $M$ are fixed, and~$\rho\to\infty$, then
\begin{equation}
\lambda_\alpha^{\rm ABP} = 2(1+\alpha)R_\alpha +\bigo(1/\rho),\qquad \lambda_\alpha^{\rm ABF} = 2R_\alpha +\bigo(1/\rho)
\label{eq:large-rho-rate-comparison}
\end{equation}
in the limit~$\rho\to\infty$, so that~$\lambda_\alpha^{\rm ABP}/\lambda_\alpha^{\rm ABF}\to 1+\alpha$ in this regime.
}

\item[ii)]{If instead $\alpha$, $R_\alpha$, and $\rho$ are fixed, and~$M\to\infty$
\begin{equation}
\label{eq:large-M-rate-comparison}
\lambda_\alpha^{\rm ABP},\lambda_\alpha^{\rm ABF} = \frac{2(1+\alpha)R_\alpha\rho^2}{M^2} + \bigo(1/M^3),
\end{equation}
in particular~$\lambda_\alpha^{\rm ABP}/\lambda_\alpha^{\rm ABF}\to 1$ in this regime.
}
\item[iii)]{If $\alpha$, $\rho$, and $M$ fixed and~$R_\alpha\to\infty$, then
\begin{equation}
\label{eq:large-R-rate-comparison}
    \lambda_\alpha^{\rm ABP},\lambda_\alpha^{\rm ABF} = 2\rho+\bigo(1/R_\alpha),
\end{equation}
and~$\lambda_\alpha^{\rm ABP}/\lambda_\alpha^{\rm ABF}\to 1$ in this regime.
}
\item[iv)]{
If~$\alpha,R_\alpha$ are fixed but~$\rho\to\infty$ and~$M/\rho\to C>0$, then
\begin{equation}
\label{eq:coupled-rho-M-rate-comparison}
    \lambda_\alpha^{\rm ABP} = \frac{2(1+\alpha)R_\alpha}{1+C^2}+\smallo(1),\quad \lambda_\alpha^{\rm ABF} = \frac{2(1+\alpha)R_\alpha}{1+C^2+\alpha}+\smallo(1),
\end{equation}
in particular
\begin{equation}
\label{eq:coupled_regime_rate_ratio}
    \frac{\lambda_\alpha^{\rm ABP}}{\lambda_\alpha^{\rm ABF}} = 1+\frac{\alpha}{1+C^2}+\smallo(1).
\end{equation}
in this regime.
}
\end{enumerate}
\end{proposition}
Let us emphasize that these are asymptotics of the explicit expressions for~$\lambda_\alpha^{\rm ABF},\lambda_\alpha^{\rm ABP}$, with the other parameters held fixed. Realizing these limits with an explicit family of potentials is a separate question, which we address in Section~\ref{sec:parametric-potentials}.

\begin{proof}The proof is organized in five steps.
\item\paragraph{Proof of Equation~\eqref{eq:full-rate-comparison}.}
We compare the two matrices arising in the optimized coercivity estimates.
Recall that
\begin{equation}
P_\alpha^{\mathrm{ABP}}
=
\begin{pmatrix}
\dfrac{1}{2(1+\alpha)R_\alpha}
&
\dfrac{M}{2(1+\alpha)R_\alpha\rho}
\\[1.2em]
\dfrac{M}{2(1+\alpha)R_\alpha\rho}
&
\dfrac{1}{2\rho}
+\dfrac{M^2}{2(1+\alpha)R_\alpha\rho^2}
\end{pmatrix},
\qquad
\lambdaopt
=
\frac{1}{\lambda_{\max}(P_\alpha^{\mathrm{ABP}})}.
\label{eq:comparison-Qhat}
\end{equation}
Recall that
\begin{equation}
P_\alpha^{\mathrm{ABF}}
=
\begin{pmatrix}
\dfrac{1}{2R_\alpha}
&
\dfrac{M}{2\sqrt{1+\alpha}\,R_\alpha\rho}
\\[1.2em]
\dfrac{M}{2\sqrt{1+\alpha}\,R_\alpha\rho}
&
\dfrac{1}{2\rho}
+\dfrac{M^2}{2(1+\alpha)R_\alpha\rho^2}
\end{pmatrix},
\qquad
\lambda_\alpha^{\mathrm{ABF}}
=
\frac{1}{\lambda_{\max}( P_\alpha^{\mathrm{ABF}})}.
\label{eq:comparison-Phat}
\end{equation}
Since
$(1+\alpha)^{-1}\leq(1+\alpha)^{-1/2}\leq1$ and $M\geq0$, both matrices
have nonnegative entries and
\[
P_\alpha^{\mathrm{ABP}}\leq P_\alpha^{\mathrm{ABF}}
\qquad\text{entrywise}.
\]
The monotonicity of the spectral radius for nonnegative matrices therefore
implies
\[
\lambda_{\max}(P_\alpha^{\mathrm{ABP}})
\leq
\lambda_{\max}(P_\alpha^{\mathrm{ABF}}).
\]
Together with Equations~\eqref{eq:comparison-Qhat} and
\eqref{eq:comparison-Phat}, this proves
Equation~\eqref{eq:full-rate-comparison}.

\item\paragraph{Asymptotics in the limit $\rho\to\infty$ when~$\alpha,R_\alpha,M$ are fixed.}
Notice that
\begin{equation}
    P_\alpha^{\rm ABP} = (2(1+\alpha)R_\alpha)^{-1}E_{11} +\bigo(1/\rho)
\end{equation}
is a symmetric perturbation in the parameter~$1/\rho$ of the rank-one matrix~$(2(1+\alpha)R_\alpha)^{-1}E_{11}$, where~$E_{ij}$ denotes the standard basis matrix whose $(i,j)$-th entry is equal to~$1$ (the others being 0). Likewise,
\begin{equation}
    P_\alpha^{\rm ABF} = (2R_\alpha)^{-1}E_{11} +\bigo(1/\rho).
\end{equation}
We use Weyl's perturbation inequalities, which states that for symmetric matrices~$S,T$, it holds $|\lambda_{\max}(S+T)-\lambda_{\max}(S)|\leq \|T\|$, see for instance~\cite[Section 1.3]{tao_rmt}. Applying this inequality twice yields
\begin{equation}
\label{eq:rate_rho_inf}
\lambda_{\max}(P_\alpha^{\rm ABF}) = \frac{1+\bigo(1/\rho)}{2R_\alpha},\qquad \lambda_{\max}(P_\alpha^{\rm ABP}) = \frac{1+\bigo(1/\rho)}{2(1+\alpha)R_\alpha},
\end{equation}
which gives Equation~\eqref{eq:large-rho-rate-comparison} upon taking reciprocals.

\item\paragraph{Asymptotics in the limit $M\to\infty$ when~$\alpha,R_\alpha,\rho$ are fixed.}
Dividing $P_\alpha^{\rm ABP}$ and~$P_\alpha^{\rm ABF}$ by~$M^2$, we find that
\begin{equation}
    M^{-2}P_\alpha^{\rm ABP},M^{-2}P_\alpha^{\rm ABF} = (2(1+\alpha)R_\alpha\rho^2)^{-1}E_{22} +\bigo(1/M)
\end{equation}
are symmetric perturbations in the parameter~$1/M$. Applying again Weyl's inequalities to these two matrices, we find after multiplying by~$M^2$,
\begin{equation}
\lambda_{\max}(P_\alpha^{\rm ABP}),\lambda_{\max}(P_\alpha^{\rm ABF}) = \frac{M^2+\bigo(M)}{2(1+\alpha)R_\alpha \rho^2}.
\end{equation}
Taking reciprocals, we obtain
\begin{equation}
    \lambda_\alpha^{\rm ABP},\lambda_\alpha^{\rm ABF} =  \frac{2(1+\alpha)R_\alpha \rho^2}{M^2 +\bigo (M)} = \frac {2(1+\alpha)R_\alpha \rho^2}{M^2}\frac1{1+\bigo(1/M)} = \frac {2(1+\alpha)R_\alpha \rho^2}{M^2}(1+\bigo(1/M)),
\end{equation}
which proves Equation~\eqref{eq:large-M-rate-comparison}.

\item\paragraph{Asymptotics in the limit $R_\alpha\to\infty$ when~$\alpha,\rho,M$ are fixed.}
As both~$P_\alpha^{\rm ABP}$ and~$P_\alpha^{\rm ABF}$ are symmetric perturbations of the rank-one matrix~$(2\rho)^{-1}E_{22}$ in the parameter~$1/R_\alpha$, repeating the same arguments proves Equation~\eqref{eq:large-R-rate-comparison}.

\item\paragraph{Asymptotics in the limit $\rho\to\infty$,~$M/\rho\to C>0$ when~$\alpha,R_\alpha$ are fixed.}
By a simple computation,
\begin{equation}
\begin{aligned}
    P_\alpha^{\rm ABP} &= \frac1{2(1+\alpha)R_\alpha}\begin{pmatrix}1&C\\C&C^2\end{pmatrix}+T_\alpha^{\rm ABP}(\rho),\\
    P_\alpha^{\rm ABF} &= \frac1{2(1+\alpha)R_\alpha}\begin{pmatrix}1+\alpha&C\sqrt{1+\alpha}\\C\sqrt{1+\alpha}&C^2\end{pmatrix}+T_\alpha^{\rm ABF}(\rho),
    \end{aligned}
\end{equation}
where~$T_\alpha^{\rm ABP}(\rho),T_\alpha^{\rm ABF}(\rho)=\smallo(1)$ in the limit~$\rho\to\infty$ are symmetric perturbations.
The limiting matrices are also rank-one, with
\begin{equation}
    \lambda_{\rm max}\begin{pmatrix}1&C\\C&C^2\end{pmatrix}=1+C^2,\quad\lambda_{\rm max}\begin{pmatrix}1+\alpha&C\sqrt{1+\alpha}\\C\sqrt{1+\alpha}&C^2\end{pmatrix} = 1+\alpha+C^2,
\end{equation}
and using Weyl's inequalities once again, we obtain Equation~\eqref{eq:coupled-rho-M-rate-comparison}.

Note that the~$\smallo(1)$ error terms in Equations~\eqref{eq:coupled-rho-M-rate-comparison} and~\eqref{eq:coupled_regime_rate_ratio} could be made quantitative if the limit~$M/\rho\to C$ were approached at an explicit rate.
\end{proof}

Let us conclude with a few remarks:
 \begin{itemize}
\item
    The marginal logarithmic Sobolev constant~$R_\alpha$ (see Equation~\eqref{eq:marginal-lsi}) never appears in the leading asymptotic term for the rate ratio~$\lambda_\alpha^{\rm ABP}/\lambda_\alpha^{\rm ABF}$. In fact, a careful examination of the different asymptotic regimes described in Proposition~\ref{prop:rate-comparison} shows that this ratio is in each case, at dominant order, a function of~$(\alpha,M/\rho)$ alone.


\item
For large $\rho$ (good collective variable) at fixed $\alpha,R_\alpha,M$,
the ratio of these bounds tends to $1+\alpha$. Consistently, when conditional laws
are close to equilibrium, replacing $A_t'$ by $A'$ in
\eqref{eq:abp-marginal} and~\eqref{eq:abf-marginal} gives marginal
generators differing by exactly this factor. 

\item
For $R_\alpha\to\infty$ at fixed $\alpha,\rho,M$, both bounds tend to
$2\rho$, reflecting that the bottleneck lies in sampling of the degrees
of freedom orthogonal to $\xi$. This formal parameter
limit differs from $\alpha\to\infty$ for a fixed potential on the
unit torus, where the optimal $R_\alpha$ tends to $4\pi^2$.

\item
For large $M$ with the other parameters fixed, both bounds have the
same leading behavior of order $M^{-2}$.

\item
When~$M$ is large and~$\rho$ scales with $M$, the ratio $\lambda_\alpha^{\rm ABP}/\lambda_\alpha^{\rm ABF}$ behaves like~$1+ \alpha/(1+C^2)$ at dominant order. This behavior is consistent with the large-$\rho$ and large-$M$ regimes, which correspond respectively to the limits~$C\to 0$ and~$C\to \infty$.
 \end{itemize}

\section{Numerical experiments}\label{sec:num_exp}

The goal of this section is to illustrate the comparison results of Section~\ref{sec:CV},
namely Proposition~\ref{prop:rate-comparison}, 
as well as Theorems~\ref{thm:exponential-convergence} and~\ref{thm:abf-exponential-convergence},
and to test whether they persist for the adaptive algorithms used in practice.
We first present in Section~\ref{sec:num-setup} the family of potentials we use and the quantities we compare.
Then, in Section~\ref{sec:num-pde}, we solve the nonlinear Fokker--Planck equations~\eqref{eq:ABP_fp} and~\eqref{eq:abf-dynamics} in dimension~$2$ with a finite element method.
The marginals and the conditional expectations are computed from the discrete density itself,
so that the decay rates are obtained without any statistical error.
Finally, in Section~\ref{sec:num-particles}, we simulate the two methods close to how they are implemented in practice,
with a finite number of interacting particles and estimators built from their history,
in dimension~$3$. The codes used to produce the numerical results are available online: \url{https://github.com/noeblassel/ABF_ABP_dynamics}.

\subsection{Setting of the simulations}
\label{sec:num-setup}
\label{sec:parametric-potentials}

\begin{figure}[htbp]
\centering
\includegraphics[width=\textwidth]{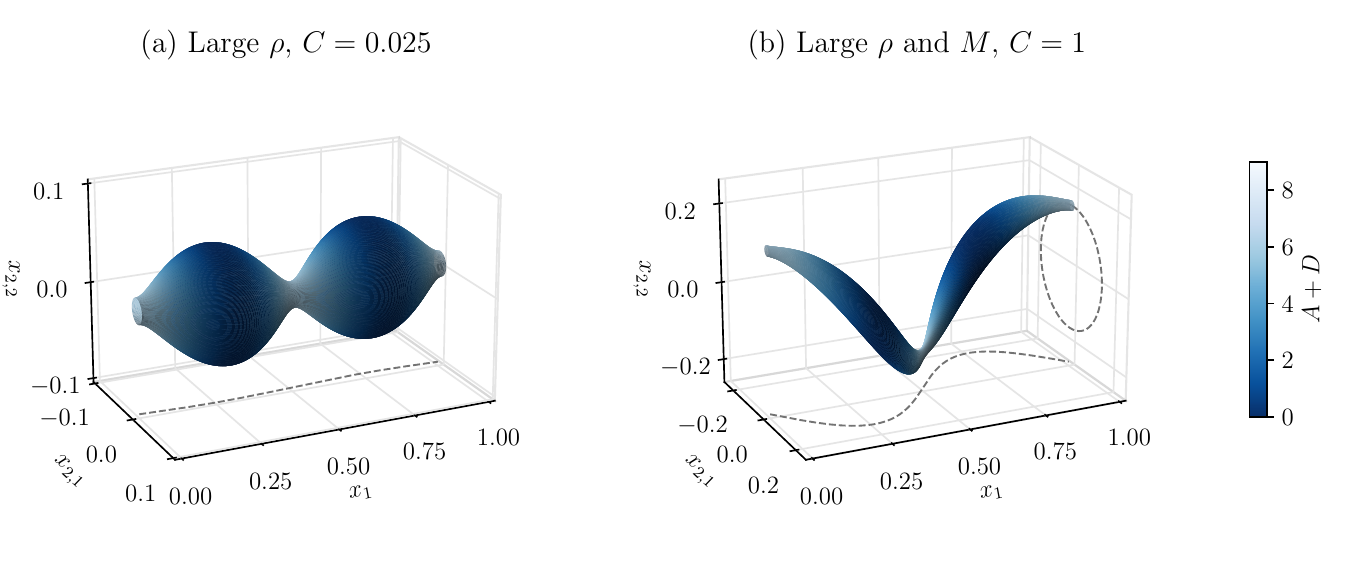}
\caption{Level sets $\{V+D=6.3\}$ of the potential~\eqref{eq:parametric_potentials} for $d=3$, with $x_2=(x_{2,1},x_{2,2})$, $D=3$ and $\rho=3600$,
in the large~$\rho$ regime~(a) and the large~$\rho$ and~$M$ regime~(b) of Table~\ref{tab:regimes}.
The color is $A+D$, where $A(x_1)=D\cos(4\pi x_1)$ is the potential of mean force.
Since the level $6.3$ is just above~$2D$, the wells appear as two reservoirs, connected through narrow necks.
In~(b), the valley winds once around the axis $\{x_2=0\}$ over a period in~$x_1$.
The scale in~$x_2$ is $2.5$ times larger in~(a).
Dashed: projections of the helix~$f$ on the plane $\{x_1=1\}$
and on the floor of the box.}
\label{fig:potential-3d}
\end{figure}

For $d\in\{2,3\}$, we consider the potentials $V:\T\times\R^{d-1}\to\R$ defined by
\begin{equation}
    \label{eq:parametric_potentials}
    V(x_1,x_2) = D \cos(4 \pi x_1) + \frac{\rho}{2} \left|x_2 - f(x_1)\right|^2,
    \qquad
    f(x_1) =
    \begin{cases}
        \dfrac{C}{2\pi} \sin(2 \pi x_1) & \text{if } d=2,\\[0.9em]
        \dfrac{C}{2\pi} \begin{pmatrix}\sin(2 \pi x_1)\\ \cos(2\pi x_1)\end{pmatrix} & \text{if } d=3,
    \end{cases}
\end{equation}
where $D>0$, $\rho>0$ and $C\geq 0$ are parameters.
The first term is a double well along the collective variable, with wells at $x_1=1/4$ and $x_1=3/4$.
The second term confines $x_2 \in \R^{d-1}$ in a valley of stiffness~$\rho$ centered at~$f(x_1)$:
a sine curve when $d=2$,
and a helix run at constant speed $|f'|\equiv C$ when $d=3$.
As noted in Footnote~\ref{footnote:general-domain}, the analysis of Section~\ref{sec:CV} holds on $\T\times\R^{d-1}$ without modification. The level sets of these potentials are shown in the left panels of Figure~\ref{fig:regimes} for~$d=2$,
and in Figure~\ref{fig:potential-3d} for~$d=3$.

The interest of this family is that the three constants of the analysis are explicit, and can be varied independently.
\begin{itemize}
    \item The conditional distributions $\psi_\infty(\cdot|x_1)$ are Gaussian, with mean $f(x_1)$ and covariance~$\rho^{-1}I_{d-1}$.
    The conditional log-Sobolev inequality~\eqref{eq:conditional-lsi} thus holds with the constant~$\rho$.
    \item Since $\partial_{x_1}\nabla_{x_2}V = -\rho f'(x_1)$, the coupling constant is $M=\rho\sup_{\T}|f'| = \rho C$.
    \item The potential of mean force is $A(x_1) = D\cos(4\pi x_1)$, up to an additive constant.
    The biased marginal $\psi_\infty^1\propto \exp\left(-D\cos(4\pi x_1)/(1+\alpha)\right)$, and therefore~$R_\alpha$, only depend on~$D/(1+\alpha)$.
\end{itemize}
In other words, $\rho$, $C=M/\rho$ and $D/(1+\alpha)$ control respectively the conditional relaxation, the coupling, and the marginal relaxation.
The four regimes of Proposition~\ref{prop:rate-comparison} are realized with the parameters of Table~\ref{tab:regimes}.
\begin{table}[htbp]
\centering
\begin{tabular}{lcccccc}
\toprule
Regime & Proposition~\ref{prop:rate-comparison} & $D$ & $\rho$ & $C=M/\rho$ & $M$ & Expected $\lambda_\alpha^{\rm ABP}/\lambda_\alpha^{\rm ABF}$\\
\midrule
Large $\rho$ & i) & $3$ & $3600$ & $0.025$ & $90$ & $\approx 1+\alpha$\\
Large $M$ & ii) & $3$ & $25$ & $20$ & $500$ & $\approx 1$\\
Large $R_\alpha$ & iii) & $0.5$ & $1$ & $0.5$ & $0.5$ & $\approx 1$\\
Large $\rho$ and $M$ & iv) & $3$ & $3600$ & $1$ & $3600$ & $\approx 1+\alpha/2$\\
\bottomrule
\end{tabular}
\caption{Parameters of the four regimes of Proposition~\ref{prop:rate-comparison}.
In the large~$R_\alpha$ regime, the spectral gap~$\kappa_\alpha$ of the marginal, which plays the role of~$R_\alpha$ (see below), lies between $28$ and~$38$ for $\alpha\in[0.5,10]$, much larger than $\rho=1$.}
\label{tab:regimes}
\end{table}

The rates $\lambda_\alpha^{\rm ABP}$ and $\lambda_\alpha^{\rm ABF}$ of Theorems~\ref{thm:exponential-convergence} and~\ref{thm:abf-exponential-convergence} 
depend on the log-Sobolev constant~$R_\alpha$ of~$\psi^1_\infty$, which is not explicit and difficult to estimate numerically.
The Holley--Stroock bound~\eqref{eq:explicit-marginal-lsi} is too pessimistic to be compared with simulations. In the following, we replace~$R_\alpha$ by the Poincaré constant~$\kappa_\alpha$ of~$\psi_\infty^1$,
namely the spectral gap of the operator~$\varphi\mapsto\varphi''-\frac{A'}{1+\alpha}\varphi'$ on~$L^2(\T)$, which is a lower bound for $R_\alpha$~\cite{BGL}.

\subsection{Finite element simulations of the nonlinear Fokker--Planck equations}
\label{sec:num-pde}
\label{sec:pde-discr}

In dimension~$d=2$, we discretize the nonlinear Fokker--Planck equations~\eqref{eq:ABP_fp} and~\eqref{eq:abf-dynamics} using a finite-element scheme.
Since the marginal~$\psi^1_t$ and the instantaneous mean force~$A'_t$ are computed from the discrete density, the only source of error is the space and time discretization.

\paragraph{Space discretization.}
We discretize the two-dimensional domain using a structured mesh of the domain
$$
\Omega=\{(x_1,f(x_1)+\eta),\,x_1\in\T,\,\eta \in(-L/\sqrt\rho,L/\sqrt\rho)\},
$$
with periodic boundary conditions in~$x_1$, and no-flux Neumann boundary conditions on the boundary~$\{(x_1,f(x_1)\pm L/\sqrt\rho),\,x_1\in\T\}$. The value $L=6$ is taken large enough for~$\psi_\infty$ to be negligible at the boundary.
Our two dimensional trial space $V_2$ is the linear span of $\mathbb P_1$ elements on a column-structured triangular mesh with $n_1\times (n_2+1)$ nodes, where $n_1=512$ and $n_2=48$ for all experiments, except in the large-$M$ regime (see Figure~\ref{fig:regime-M} below) where a finer mesh with~$n_1=1024$ and~$n_2=96$ was used.

To represent marginal quantities, we also construct a one-dimensional trial space $V_1$, spanned by $\mathbb P_1$ elements on a regular mesh of $\T$ with $n_1$ nodes. We denote by $R:V_1\to V_2$ the Lagrangian interpolation operator sending an element of $V_1$ to an element of $V_2$ constant with respect to $x_2$. Let us also introduce the approximation $\Pi^1:V_2 \to V_1$ of the marginalization operator $\psi \to \psi^1$ defined by a variational relation. For any $\psi \in V_2$, $\Pi^1 \psi \in V_1$ is such that:
$$
\,\forall \,v\in V_1,\qquad\int_\T (\Pi^1 \psi)(x_1) v(x_1)\,\dd x_1 =\int_\Omega \psi(x_1,x_2) (Rv)(x_1,x_2) \,\dd x_1\,\dd x_2.
$$
This can be written in matrix form (with a slight abuse of notation, $\psi$ and $\Pi^1 \psi$ both denote the elements of $V_2$ and $V_1$ and their nodal values):
$$
\Pi^1 \psi = M_1^{-1} R^\top M_2\psi,
$$
where $M_1$ (resp. $M_2$) denotes the Gram matrix of $V_1$ (resp. $V_2$) for the $L^2$-inner product. We also denote, for any $\psi \in V_2$, $P\psi = R \Pi^1 \psi = R M_1^{-1} R^\top M_2 \psi$ the re-extended marginal.

\paragraph{Time discretization.}
We use an implicit scheme with time step~$\Delta t$, in which the nonlinear coefficients are evaluated at the known density~$\psi^n$, so that each step only requires solving a linear system. Namely, the scheme is defined by requiring that $\psi^{n+1}$ satisfies, for all test functions~$v\in V_2$,
\begin{equation}
\label{eq:fem-scheme}
\frac{1}{\Delta t}\int_\Omega(\psi^{n+1}-\psi^n)v
+\int_\Omega\left(\psi^{n+1}\nabla V+\nabla\psi^{n+1}\right)\cdot\nabla v
+b(\psi^{n+1},v;\psi^n)=0 .
\end{equation}
The two methods only differ in the definition of the bilinear form~$b(\cdot,\cdot;\psi^n)$.
\begin{itemize}
\item For ABF, the bias is an advection term driven by the mean force evaluated at $\psi^n$:
\[
b(\psi,v;\psi^n) = -\frac{\alpha}{1+\alpha}\int_\Omega A'^{\,n}\,\psi\,\partial_1 v,
\]
where $A'^{\, n}$ is defined by
\[
A'^{\,n} =  (\partial_{x_1} V \psi^ n)^1/ \max((\psi^n)^1,\varepsilon),
\]
with a small parameter $\varepsilon=10^{-10}$ to avoid loss of floating-point precision due to regions of low density.

\item For ABP, we write $\psi\,\partial_1\ln\psi^1 = \psi(\cdot|x_1)\,\partial_1\psi^1$, evaluate the conditional distribution at $\psi^n$, and make the differential contribution implicit, which gives
\[
b(\psi,v;\psi^n) = \alpha\int_\Omega \frac{\psi^n}{\max((\psi^n)^1,\varepsilon)}\,\partial_1(P\psi)\,\partial_1 v,
\]
where $P\psi$ denotes the re-extended marginalization operator introduced in the previous paragraph. This scheme avoids in particular evaluating the unbounded velocity $\partial_1\ln\psi^1$.
\end{itemize}
The Galerkin matrix of the first two terms of~\eqref{eq:fem-scheme} does not depend on~$n$:
it is assembled and factorized once,
and used as a preconditioner in a GMRES solver at each step of the implicit scheme. Since the Galerkin representation of $P$ is a large dense matrix (since it involves the inverse Gram matrix $M_1^{-1}$), it is never assembled explicitly, and the ABP operator is instead applied matrix-free at each iteration of the solver (this involves only sparse vector-matrix multiplications and solving a sparse linear system $M_1 x= y$ in the small space $V_1$). After each step of either scheme, negative values of $\psi^{n+1}$ are set to zero and the density is renormalized to maintain unit $L^1$-norm in $V_2$.

For all experiments, we use a timestep $\Delta t=3\times 10^{-3} / \lambda$, where $\lambda\in\{\lambda_\alpha^{\rm ABP},\lambda_\alpha^{\rm ABF}\}$ is the convergence rate predicted by Theorems~\ref{thm:exponential-convergence} and~\ref{thm:abf-exponential-convergence} for a given choice of potential and $\alpha$.
Similarly, all simulations were run for a total time of $T=30/\lambda$, corresponding to~$10^4$ timesteps.

The schemes are implemented in FreeFEM~\cite{Hecht2012}.

\paragraph{Initial condition and measured rates.}
Both methods start from the same initial density~$\psi^0$, given by an isotropic Gaussian density centered at $(0.3,f(0.3)+0.5/\sqrt\rho)$ with a standard deviation of $0.05$, periodized over three neighboring cells in $x_1$ and normalized to have unit $L^1$-norm in $V_2$. The shift $0.5/\sqrt{\rho}$ in $x_2$ for the mean initial condition is meant to excite transverse relaxation modes. 

The relative entropy $\Ent(\psi_{n\Delta t}|\psi_\infty)$ is approximated by the integral
\begin{equation}
    \label{eq:kl_approx}
   \Ent_n = \int_\Omega \psi^n \log(\max(\psi^n,\varepsilon_{\rm KL})/\psi^\infty_{\rm num}),
\end{equation}
where $\psi^\infty_{\rm num}\in V_2$ is a fixed-point of the numerical scheme. This fixed-point is obtained by interpolating the continuous steady-state~$\psi_\infty$,  into $\psi^0_{\rm num}\in V_2$ and iterating the rule~\eqref{eq:fem-scheme} with the same timestep $\Delta t$ (including clamping and $L^1$-normalization)
until the convergence criterion~$\|\psi^{n+1}_{\rm num}-\psi^n_{\rm num}\|_{L^1(\Omega)}<10^{-11}$ is met.
A small parameter $\varepsilon_{\rm KL}=10^{-300}$ is used in~\eqref{eq:kl_approx} for numerical stability.

For each method, the convergence rate~$\lambda$ in relative entropy is obtained by a least-squares fit of $n\mapsto\log \Ent_n$ using an affine model $n\mapsto \mu - \lambda n\Delta t$, restricting to the steps $n\geq 1$ such that $\Ent_n\in(10^{-11},10^{-6})$.
These measured rates are next compared with the predicted rates of Section~\ref{sec:num-setup}.

\paragraph{The four asymptotic regimes.}
Figure~\ref{fig:regimes} shows the decay of the relative entropy in the four regimes of Table~\ref{tab:regimes}.
In all cases, the measured rates are close to the predicted ones,
and their ratio is the one given by Proposition~\ref{prop:rate-comparison}.
To be more precise:
\begin{itemize}
\item \emph{Large~$\rho$} (Figure~\ref{fig:regime-rho}).
The measured rates, $65.4$ for ABP and $23.4$ for ABF, coincide with the predicted rates to three digits,
and their ratio $2.79$ is close to $1+\alpha=2.8$:
ABP benefits from the full speedup $1+\alpha$ due to its enhanced diffusion along~$x_1$, see~\eqref{eq:abp-marginal} and~\eqref{eq:abf-marginal}.
The results are identical to three digits in the separable case $C=0$, for which the predicted rates are exact.
This illustrates the remark following Proposition~\ref{prop:rate-comparison}.
\item \emph{Large~$M$} (Figure~\ref{fig:regime-M}).
The measured rates of ABP and ABF, $0.0750$ and $0.0756$, differ by less than~$0.8\%$, with the ABF rate being slightly larger than the ABP rate, likely due to an under-resolved mesh in this regime. The predicted rates, $0.0659$ and $0.0658$, underestimate the measured rates by $12$ and~$13\%$, but capture their ratio.
Since the rates are $300$ to $900$ times smaller than in the large~$\rho$ regime,
the simulation runs much longer, up to $t\approx 455$.
\item \emph{Large~$R_\alpha$} (Figure~\ref{fig:regime-R}).
After a short transient, during which the marginal relaxes,
both relative entropies decay at the measured rate $2.00$, close to the predicted rate $1.99$ and to $2\rho=2$.
The bottleneck is the relaxation orthogonal to the collective variable,
which a bias along~$x_1$ cannot accelerate.
\item \emph{Large~$\rho$ and~$M$} (Figure~\ref{fig:regime-rhoM}).
With $C=1$, the predicted speedup $32.6/17.2\approx1.9$ is $1+\alpha/(1+C^2)$, 
see~\eqref{eq:coupled_regime_rate_ratio}.
The measured speedup is very close: $36.3/18.2\approx 2.0$.
Compared to the \textit{large $\rho$} regime, in which we expect $2.8$,
the presence of a coupling reduces the advantage of ABP.
\end{itemize}

 \begin{figure}[!htb]
    \centering
    \begin{subfigure}{0.72\textwidth}
      \centering
      \includegraphics[width=\textwidth]{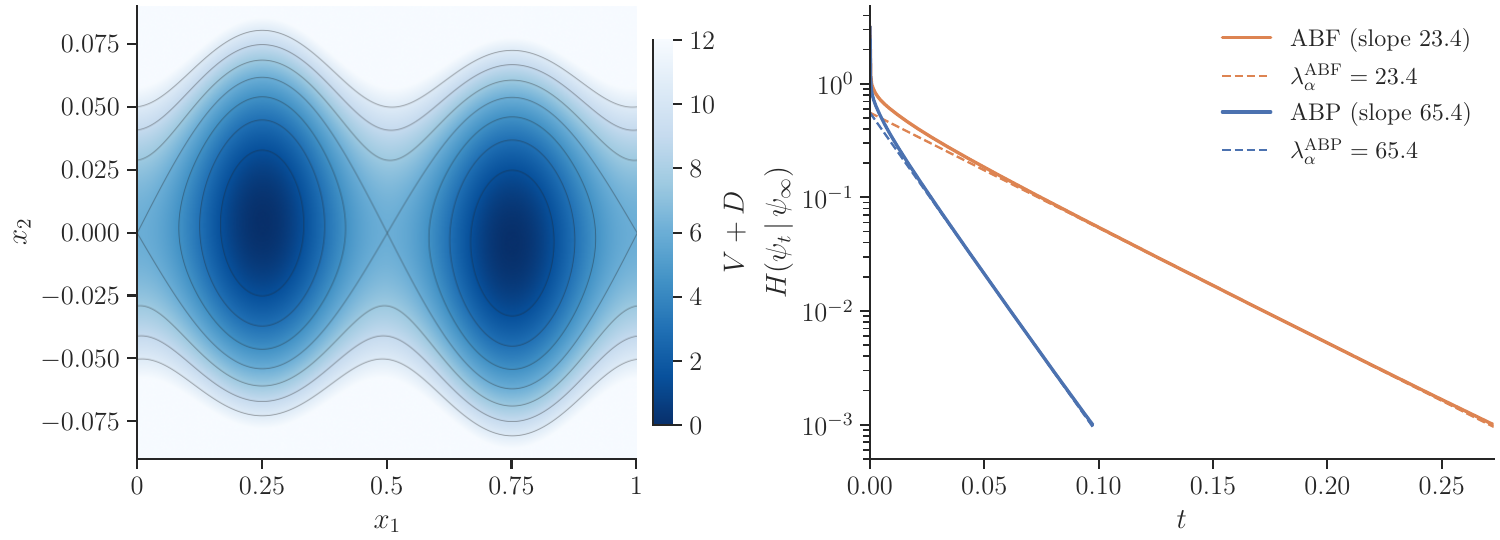}
      \caption{Large $\rho$: $D = 3$, $\rho = 3600$, $M = 90$, $\alpha = 1.8$, $\kappa_\alpha\approx 11.68$.}
      \label{fig:regime-rho}
    \end{subfigure}

    \medskip
    \begin{subfigure}{0.72\textwidth}
      \centering
      \includegraphics[width=\textwidth]{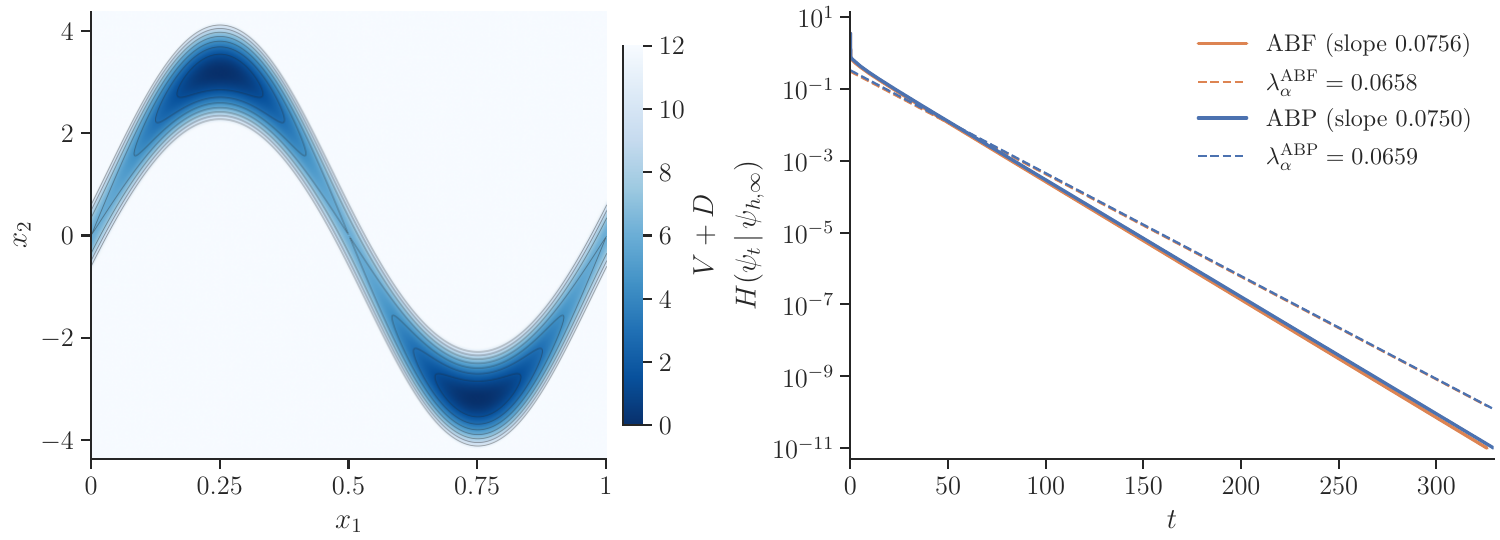}
      \caption{Large $M$: $D = 3$, $\rho = 25$, $M = 500$, $\alpha = 1$, $\kappa_\alpha\approx 6.62$.}
      \label{fig:regime-M}
    \end{subfigure}

    \medskip
    \begin{subfigure}{0.72\textwidth}
      \centering
      \includegraphics[width=\textwidth]{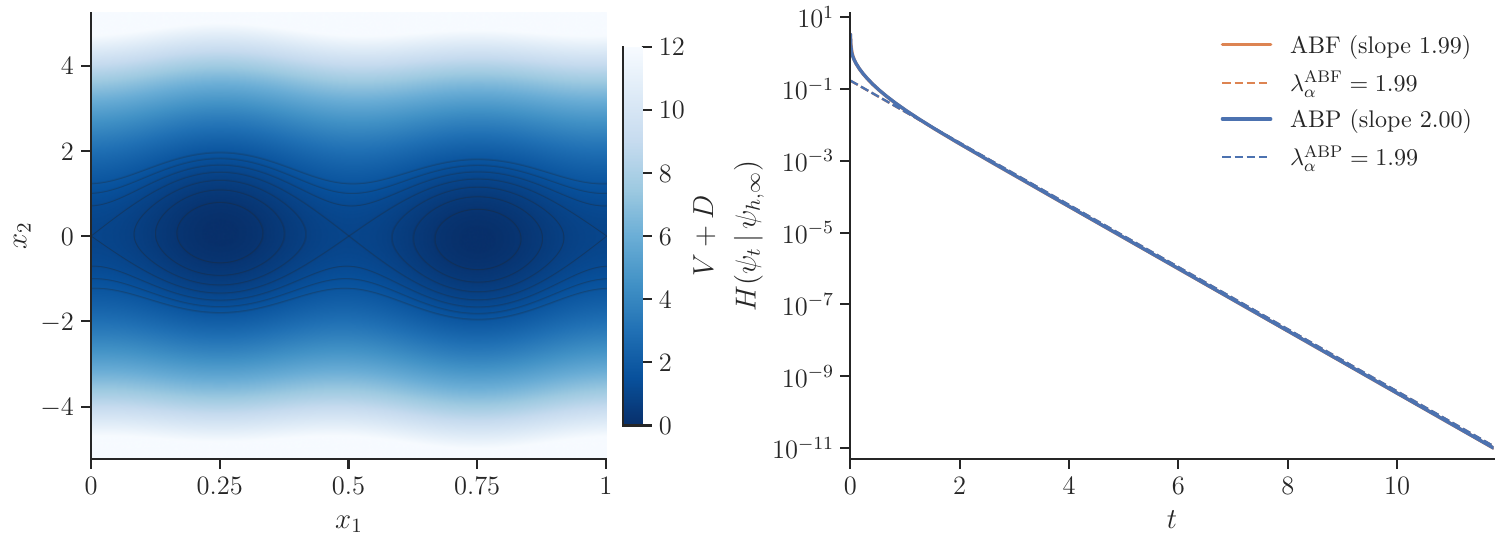}
      \caption{Large $R_\alpha$: $D = 0.5$, $\rho = 1$, $M = 0.5$, $\alpha = 1$, $\kappa_\alpha\approx 30.50$.}
      \label{fig:regime-R}
    \end{subfigure}

    \medskip
    \begin{subfigure}{0.72\textwidth}
      \centering
      \includegraphics[width=\textwidth]{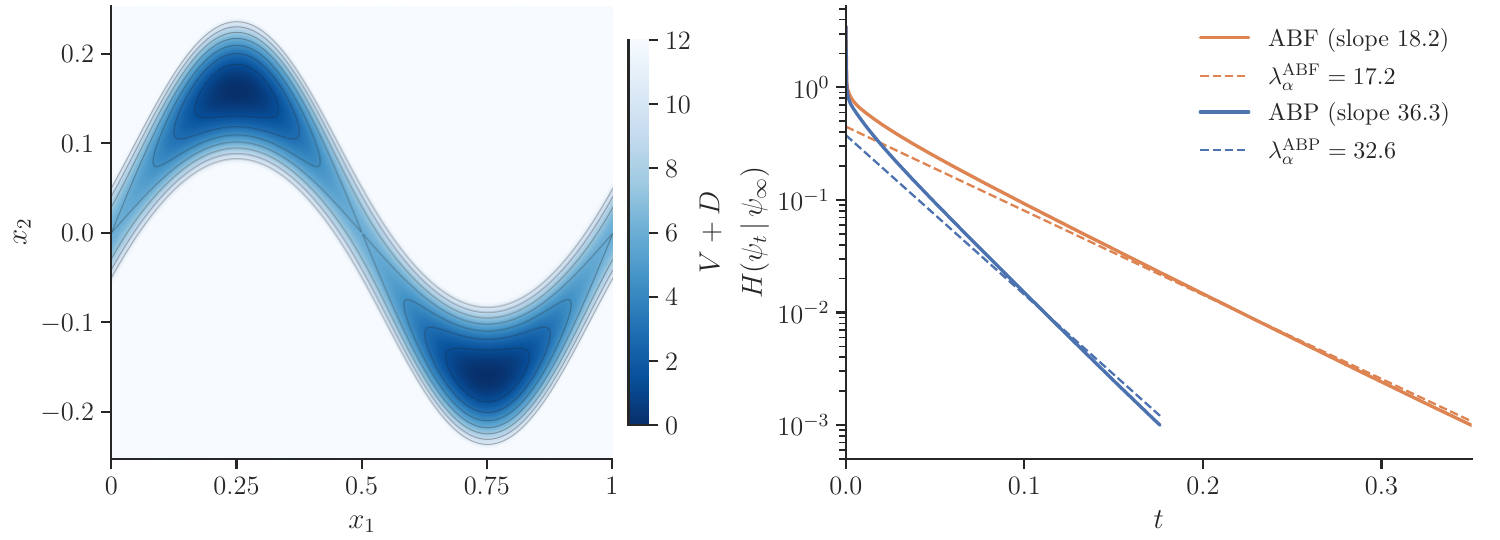}
      \caption{Large $\rho$ and~$M$: $D = 3$, $\rho = M = 3600$, $\alpha = 1.8$, $\kappa_\alpha\approx 11.68$.}
      \label{fig:regime-rhoM}
    \end{subfigure}

    \caption{Relaxation of the ABF and ABP Fokker--Planck equations ($d=2$) in the four regimes of Table~\ref{tab:regimes}.
      Left: the potential $V + D$; the scale of the $x_2$ axis changes from line to line.
      Right: relative entropy $\Ent(\psi_t | \psi_\infty)$ for both methods (solid lines), with the measured rates in the legend,
      and predicted rates $\lambda_\alpha^{\mathrm{ABF}}$ and $\lambda_\alpha^{\mathrm{ABP}}$ (dashed lines),
      given by Theorems~\ref{thm:abf-exponential-convergence} and~\ref{thm:exponential-convergence} with $R_\alpha$ replaced by the spectral gap~$\kappa_\alpha$.}
    \label{fig:regimes}
  \end{figure}

\begin{figure}[!htb]
\centering
\includegraphics[width=0.9\textwidth]{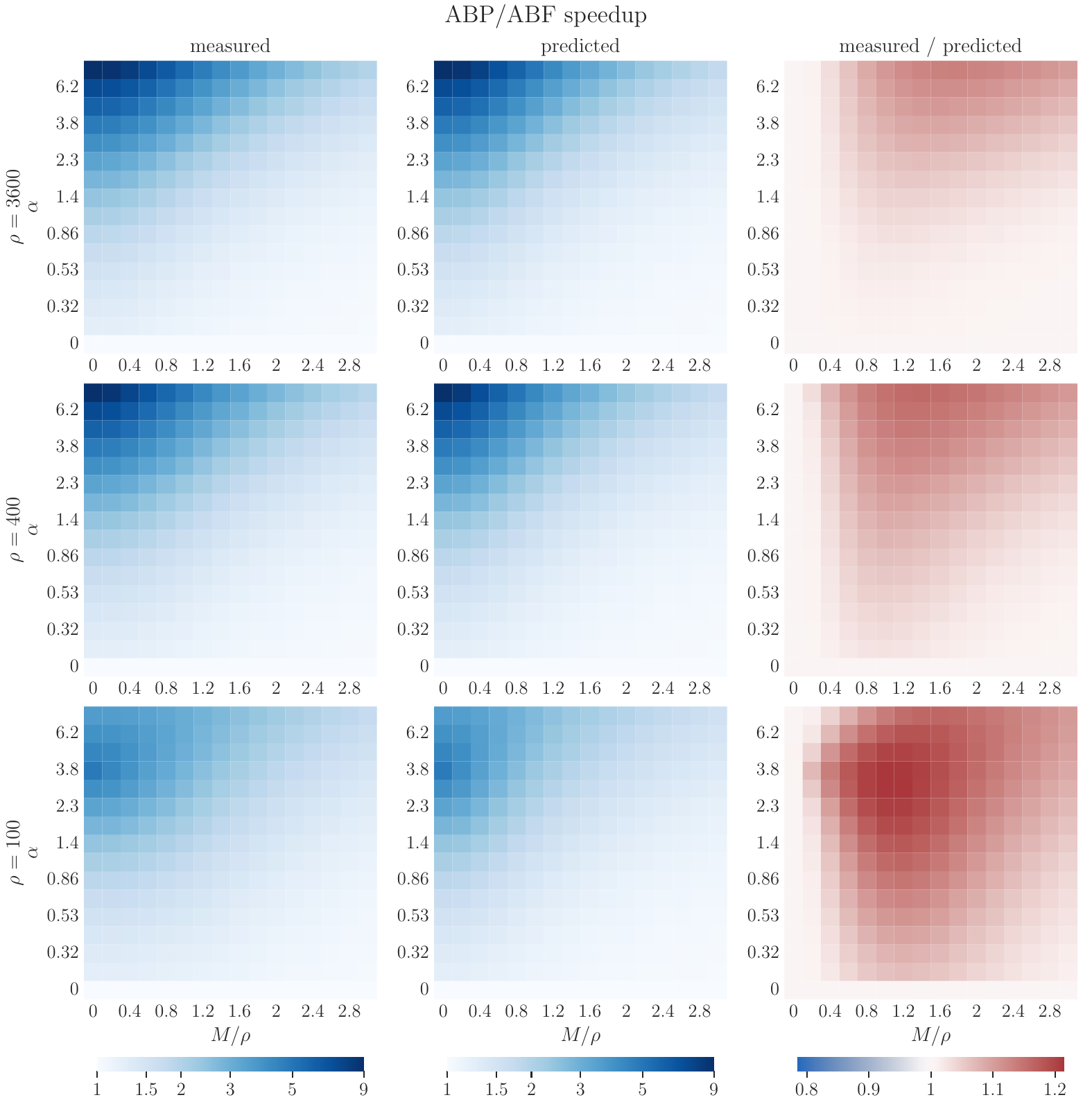}
\caption{Speedup of ABP over ABF for the Fokker--Planck equations ($d=2$, $D=3$), as a function of~$\alpha$ and~$M/\rho$, for $\rho=3600$, $400$ and~$100$ (top to bottom).
Left: ratio of the measured rates.
Middle: ratio $\lambda_\alpha^{\rm ABP}/\lambda_\alpha^{\rm ABF}$ of the predicted rates.
Right: ratio of the two, in red when the measured speedup exceeds the predicted one.}
\label{fig:rate-ratios}
\end{figure}

\paragraph{Systematic comparison.}
Figure~\ref{fig:rate-ratios} compares the measured speedup, namely the ratio of the measured rates of ABP and ABF,
with the predicted speedup $\lambda_\alpha^{\rm ABP}/\lambda_\alpha^{\rm ABF}$,
for $D=3$,~$\rho\in\{100,400,3600\}$, $\alpha\in[0,10]$ and $M/\rho\in[0,3]$.
Visually, the measured speedup follows the predicted one on the whole grid:
it is maximal, close to $1+\alpha$, when $M/\rho$ is small,
and it decreases to~$1$ as $M/\rho$ grows, as in~\eqref{eq:coupled_regime_rate_ratio}.

\subsection{Interacting particle simulations in dimension three}
\label{sec:num-particles}

In practice, ABP and ABF are used with a finite number of interacting particles,
with biases estimated from their current and past positions. We investigate whether the trends observed in the PDE simulations of Section~\ref{sec:num-pde} persist in this setup. We use the potential~\eqref{eq:parametric_potentials} in dimension $d=3$ and the four parameter regimes of Table~\ref{tab:regimes}. For each regime, we compare ABP and ABF at $\alpha\in\{0.5,1,3,7,10\}$, using the decay rate ratio derived in Section~\ref{sec:CV} as a benchmark.

\paragraph{The algorithm.}
The $N=16$ particles $X_n^j=(x_{1,n}^j,x_{2,n}^j)\in\T\times\R^2$
interact only through a common biasing force $b_{t_n}$.
At time $t_n=n\Delta t$, the Euler--Maruyama update reads
\[
\begin{aligned}
x_{1,n+1}^j
&=\Bigl[x_{1,n}^j+\Delta t\bigl(b_{t_n}(x_{1,n}^j)
-\partial_1 V(X_n^j)\bigr)+\sqrt{2\Delta t}\,G_{1,n}^j\Bigr]\bmod 1,\\
x_{2,n+1}^j
&=x_{2,n}^j-\rho\Delta t\bigl(x_{2,n}^j-f(x_{1,n}^j)\bigr)
+\sqrt{2\Delta t}\,G_{2,n}^j,
\end{aligned}
\]
where the $G_n^j=(G_{1,n}^j,G_{2,n}^j)$ are independent standard
Gaussian vectors in $\R\times\R^2$ across particles and time steps.
Let $\mathcal T_t\subseteq\{0,\Delta t,\ldots,t\}$ denote all sampling
times up to and including time $t$ (which is assumed to be a multiple of $\Delta t$), and write $X^j(t_n)=X_n^j$.
Using the periodic Gaussian kernel
\[
K_h(z)=\frac{1}{\sqrt{2\pi}\,h}
\sum_{k\in\Z}\exp\left(-\frac{(z+k)^2}{2h^2}\right),
\]
we compute
\[
\begin{aligned}
\widehat m_t(z)
&=\frac{1}{N|\mathcal T_t|}
\sum_{s\in\mathcal T_t}\sum_{j=1}^N K_{h_s}(z-x_1^j(s)),\\
\widehat F_t(z)
&=\frac{1}{N|\mathcal T_t|}
\sum_{s\in\mathcal T_t}\sum_{j=1}^N K_{h_s}(z-x_1^j(s))\,
\partial_1V(X^j(s)).
\end{aligned}
\]
Each sample retains the bandwidth $h_s$ assigned at deposition time
$s$. Subsequent bandwidth updates apply only to new samples. The two methods update their biasing forces according to
\[
b_t^{\rm ABP}=-\alpha\,\partial_z\ln\widehat m_t,
\qquad
b_t^{\rm ABF}=\frac{\alpha}{1+\alpha}\,\frac{\widehat F_t}{\widehat m_t}.
\]
Both forces derive from bias potentials, $b_t^{\mathrm{ABP}/\mathrm{ABF}}=-\partial_z V_t^{{\rm b},\mathrm{ABP}/\mathrm{ABF}}$ where, up to additive constants,
\[
V_t^{\rm b,ABP}=\alpha\ln\widehat m_t,
\qquad
V_t^{\rm b,ABF}(z)=-\frac{\alpha}{1+\alpha}\int_0^z
\Bigl(\frac{\widehat F_t}{\widehat m_t}(y)-\int_{\T}\frac{\widehat F_t}{\widehat m_t}\Bigr)\,dy.
\]
When a statement applies to both methods, we write $V^{\rm b}_t$.
Pooling past observations can reduce sampling fluctuations at moderate $N$, as in other adaptive sampling methods such as OPES~\cite{InvernizziParrinello2020}, which is useful for studying biological systems too large for high~$N$ simulations. It gives the bias a memory of earlier particle distributions. Neither the analysis of Section~\ref{sec:CV} nor the PDE simulations of Section~\ref{sec:num-pde} include this effect. Formally, setting $\mathcal T_t=\{t\}$ and taking the successive limits $N\to\infty$, $h\to0$ and $\Delta t\to0$ for a fixed-bandwidth scheme recovers~\eqref{eq:ABP} and~\eqref{eq:ABF}. In practice, we choose to keep the memory of the whole trajectory, hence~$\mathcal T_t = \{0,\Delta t,\ldots,t\}$.

\paragraph{Selection of the bandwidth.}
For both algorithms, we adapt the bandwidth using the one-dimensional
Silverman scaling employed in OPES~\cite{InvernizziParrinello2020} and FK-eABF~\cite{KangVermaSonpalShojiChipotPfaendtner2026},
\[
h_t=h_{\rm ref}\left(\frac{3N_{\rm eff}(t)}{4}\right)^{-1/5}.
\]
The reference scale $h_{\rm ref}$ is the standard deviation of $x_1$ under the
unbiased equilibrium distribution conditioned on $x_1\in(0,1/2)$, giving $h_{\rm ref}=0.12$ for the large~$R_\alpha$ regime, and $h_{\rm ref}=0.05$ for all the other regimes.
The biases are updated at every timestep $\Delta t$. For each $s\in \mathcal{T}_t$, we fix the additive constant in $V^{\rm b, {\rm ABP}/{\rm ABF}}_s$ so that $\sum_{j=1}^N w_j(s) = 1$. We then pool the weights over the full history and set
\[
N_{\rm eff}(t)=\frac{\bigl(\sum_{s\in\mathcal T_t}\sum_{j=1}^N w_j(s)\bigr)^2}
{\sum_{s\in\mathcal T_t}\sum_{j=1}^N w_j(s)^2},
\qquad
w_j(s)=e^{V_s^{\rm b}(x_1^j(s))}.
\]
The estimators $\widehat m_t$ and $\widehat F_t$ remain unweighted. 

\paragraph{Initial conditions and observables.}
We initialize the bias at zero and draw the $N$ initial positions
independently from the unbiased equilibrium distribution conditioned
on $x_1\in(0,1/2)$. Specifically, with the notations of Section~\ref{sec:num-setup} and~\eqref{eq:parametric_potentials}:
\[
x_1^j(0)\sim
\frac{e^{-A(x_1)}\mathbf{1}_{(0,1/2)}(x_1)}
{\int_0^{1/2}e^{-A(z)}\,dz},
\qquad
x_2^j(0)\mid x_1^j(0)
\sim \mathcal N(f(x_1^j(0)),\rho^{-1}I_2).
\]

To quantify the converence to stationarity, we monitor the well imbalance
\[
S_{{\rm ABF}/{\rm ABP}}(t)=\frac1N\sum_{j=1}^N\sin(2\pi x_1^{j,{{\rm ABF}/{\rm ABP}}}(t)).
\]
Since $\sin(2\pi x_1)=\pm1$ at the two well minima, $S(t)$ approximately measures the difference between their populations. Its equilibrium expectation is zero, so negative values indicate an overshoot towards the initially unoccupied well.

In the large $R_\alpha$ regime, the bottleneck for convergence to stationarity is better captured by the relaxation orthogonal to the collective. We thus also introduce the transverse observable:
\[
    u_1(t) = \frac{\sqrt{\rho}}{N} \sum_{j=1}^N \left(x_{2,1}^{j}(t) - \frac{C}{2\pi}\sin(2\pi x_1^{j}(t))\right),
\]
 where $x_{2,1}^{j}$ is the first coordinate orthogonal to the CV for the $j$-th particle (we use the notation from~\eqref{eq:parametric_potentials}).
 
Unless otherwise stated, we average over $64$ independent runs ($16$ in the large~$M$ regime). Within each run, ABP and ABF use the same initial positions, time step and Brownian increments.

\paragraph{Metrics.}
We compare the convergence speed of the methods over a common time horizon $T$ using three dimensionless ratios.

First, we estimate the time rescaling that best aligns the two mean
curves over their common time interval. With $T_\gamma=\min(T,T/\gamma)$,
we set
\begin{equation}
\widehat\gamma=\operatorname*{argmin}_{\gamma>0}
\frac{\int_0^{T_\gamma}
\bigl(\bar S_{\rm ABP}(t)-\bar S_{\rm ABF}(\gamma t)\bigr)^2\,dt}
{\int_0^{T_\gamma}\bar S_{\rm ABP}(t)^2\,dt},
\label{eq:metric_gamma}
\end{equation}
where  $\bar S_{{\rm ABF}/{\rm ABP}}(t)=R^{-1}\sum_{r=1}^R S_{{\rm ABF}/{\rm ABP}}^r(t)$ denote
the mean imbalance over $R$ runs.
For two exponential decays with the same nonzero initial value, this
criterion recovers the ABP decay rate divided by the ABF decay rate.
More generally, it summarizes the relative timing of two curves that have a similar behavior without assuming a particular decay law.

Second, we quantify the relative exploration behaviors of ABF and ABP by recording the first time any particle in run $r$ reaches
the center of the initially empty well. More precisely, for $D\in\{\mathrm{ABP},\mathrm{ABF}\}$,
using linear interpolation in time, we define the first passage time
\begin{equation}
\tau_{\mathrm{FP},r}^{D} =\inf\left\{t\ge0:\ \exists j\in\{1,\ldots,N\},\
\widetilde x_{1,r}^{j,D}(t) = \tfrac34 \bmod 1\right\},\quad
R_{\mathrm{FP}} =\frac{R^{-1}\sum_{r=1}^R\tau_{\mathrm{FP},r}^{\mathrm{ABF}}}
{R^{-1}\sum_{r=1}^R\tau_{\mathrm{FP},r}^{\mathrm{ABP}}}.
\label{eq:metric_FP}
\end{equation}
Notice that the target set accounts for arrivals from either direction on the torus.

Finally, we estimate the relative convergence time to stationary by considering how long it takes the mean imbalance to enter
a prescribed band and remain there until the end of the simulation. More precisely,
for each method, we set
\[
t^{{\rm ABF}/{\rm ABP}}_a=\inf \left\{t\in[0,T]:\ \forall s\in[t,T],\, |\bar S_{{\rm ABF}/{\rm ABP}}(s)|\le \frac{a}{\sqrt{R}} \cdot\sigma_\infty\right\},
\]
with $\sigma_\infty^2=\frac1N\operatorname{Var}_{m_\infty}
\bigl(\sin(2\pi x_1)\bigr)$ and $m_\infty(z)\propto e^{-A(z)/(1+\alpha)}$.
We compute $\sigma_\infty$ using numerical integration.
For each regime and value of $\alpha$, we inspect the two curves
$a\mapsto t_a$ and choose a common lower threshold $a_*$ as follows: for small $a$, $t_a=T$, and we choose $a_*$ as the smallest $a$ for which $t_a$ sharply decreases to a plateau.
To reduce sensitivity to this choice,
we average over a range of thresholds and report the ratio of settling times:
\begin{equation}
\bar t^{{\rm ABF}/{\rm ABP}}=\frac{1}{a_*}\int_{a_*}^{2a_*}t^{{\rm ABF}/{\rm ABP}}_a\,da,
\qquad
R_{\mathrm{sett}}=\frac{\bar t^{\mathrm{ABF}}}{\bar t^{\mathrm{ABP}}}.
\label{eq:metric_settling}
\end{equation}

 In the large-$R_\alpha$ regime, we compute only
\eqref{eq:metric_gamma} and~\eqref{eq:metric_settling}, using the transverse observable $u_1$ in place of $S$. We drop $R_{\rm FP}$ because it has no analogue for $u_1$. We will consider the three metrics $\hat\gamma$, $R_{\rm FP}$ and $R_{\rm sett}$ to compare ABP with ABF: values greater than one mean that ABP is faster than ABF for the considered metric. 

\begin{figure}
    \centering
    \includegraphics[width=0.75\linewidth]{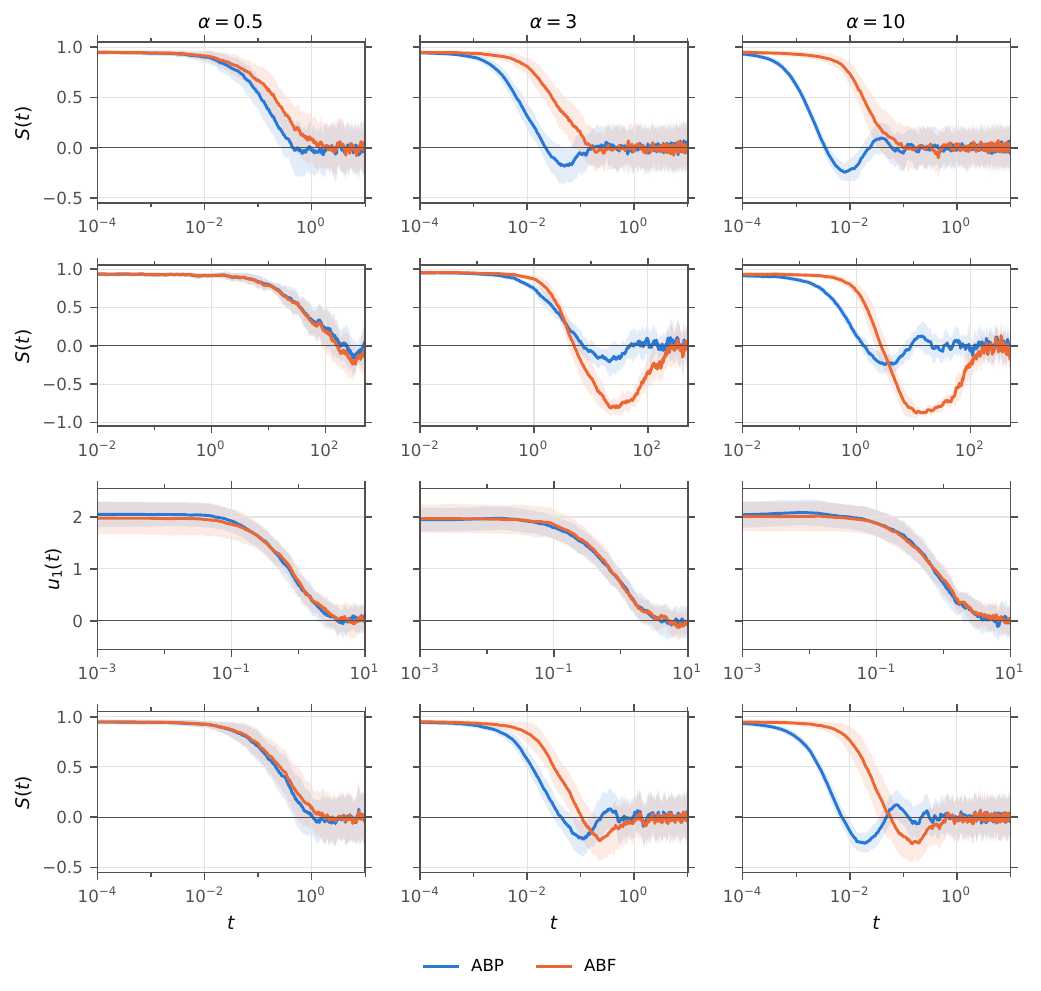}
    \caption{Ensemble means of $S(t)$ and $u_1(t)$ for ABP and ABF at
different values of $\alpha$. From top to bottom, the rows correspond
to large $\rho$, large $M$, large $R_\alpha$, and jointly large $\rho$
and $M$. The oscillations in the mean imbalance are particularly
pronounced at large $\alpha$ and cannot be captured by a single
decaying exponential. Shaded bands indicate $95\%$ confidence intervals.}
\label{fig:plots_s}
\end{figure}

\begin{figure}[!htb]
\centering
\includegraphics[width=0.9\textwidth]{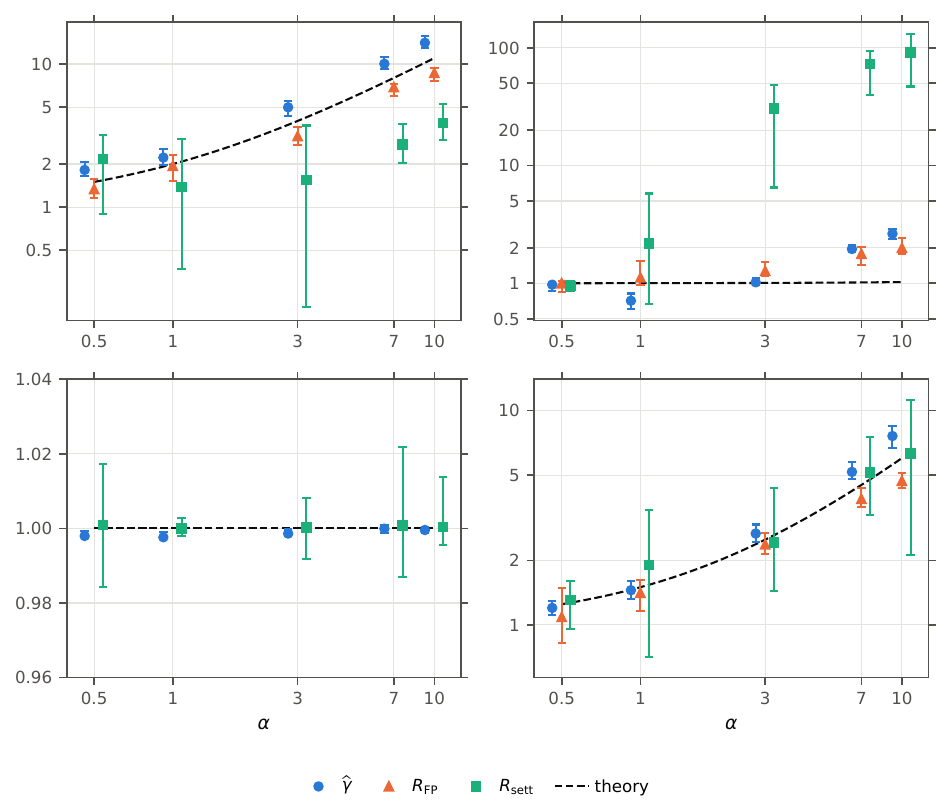}
\caption{Time rescaling~$\widehat\gamma$, first-passage ratio $R_{\mathrm{FP}}$ and settling time ratio $R_{\mathrm{sett}}$ as a function of~$\alpha$, compared to the theoretical rate ratio from Section~\ref{sec:CV}. $\widehat\gamma$ and $R_{\mathrm{FP}}$ are roughly in agreement with the theory, thus showing faster exploration and more aggressive decay when $\rho$ is large. $R_{\mathrm{sett}}$, which evaluates statistical convergence, is further from the predicted results of Section~\ref{sec:CV}.
Upper left: large~$\rho$ regime.
Upper right: large~$M$ regime.
Lower left: large~$R_\alpha$ regime, computed on~$u_1$.
Lower right: large~$\rho$ and $M$ regime.}
\label{fig:particles-gamma}
\end{figure}

\paragraph{Exploration versus relaxation.}
Figure~\ref{fig:particles-gamma} compare the three ratios with the theoretical rate ratio~$\gamma$ of
Section~\ref{sec:CV} for the four regimes introduced above, see Table~\ref{tab:regimes}.





In the large-$\rho$ and joint large-$\rho$, large-$M$ regimes,
both the time-rescaling factor $\widehat\gamma$ and the
first-passage ratio $R_{\mathrm{FP}}$ exhibit an approximately
linear dependence on $\alpha$, consistent with the theoretical
predictions $1+\alpha$ and $1+\alpha/(1 + C^2)$, respectively.
The reduction in acceleration induced by the coupling is
also well reproduced.

In the large-$M$ regime, both acceleration factors remain
substantially smaller than in the large-$\rho$ regimes,
in qualitative agreement with the theoretical prediction
$\gamma\simeq 1$.

The threshold-averaged settling ratio $R_{\mathrm{sett}}$
exhibits a markedly different behavior. In the large-$\rho$
regime, the observed acceleration is generally smaller than
predicted, whereas it is substantially larger in the large-$M$
regime. The settling time is particularly sensitive to
persistent oscillatory transients, as illustrated in
Figure~\ref{fig:plots_s}. Such behavior arise
from the history dependence of the empirical biases, which
lies outside the scope of the theoretical analysis.
The joint large-$\rho$, large-$M$ regime exhibits the most
consistent agreement across all three metrics.

In the large-$R_\alpha$ regime, both ratios computed on $u_1$ stay very close to one: neither bias accelerates the direction orthogonal to the CV, which highlights the importance of choosing the right collective variable.

In summary, when $\rho$ is large, ABP explores faster than ABF by a factor linear
in~$\alpha$, as predicted. However, faster exploration
does not necessarily translate into a comparable acceleration
of the relaxation towards stationarity.

\paragraph{Free energy estimation.}
In practice, adaptive methods are also used to estimate the potential of mean force~$A$. Each method provides an estimate of~$A$ from its bias: $-(1+\alpha)\ln\widehat m_t$ for ABP, and the primitive of $\widehat F_t/\widehat m_t$ for ABF. We now measure the accuracy of those estimates, using the relative error weighted according to $m_\infty$:
\[
\mathcal E(\widehat A_t)=
\left(\frac{\operatorname{Var}_{m_\infty}(\widehat A_t-A)}
{\operatorname{Var}_{m_\infty}(A)}\right)^{1/2}.
\]
We also add a third experimental setup, called ABP+MFI, which uses ABP dynamics for sampling, but reconstructs the free energy using the ABF estimator on the samples collected from ABP's trajectory:
\begin{equation*}
\widehat A^{\rm F}_t(z)=\int_0^z\left(\frac{\widehat F_t}{\widehat m_t}-\int_{\T}\frac{\widehat F_t}{\widehat m_t}\right).
\end{equation*}
Since the bias of ABP depends only on~$x_1$, it leaves the conditional
equilibrium $\psi_\infty(\cdot|x_1)$ invariant. Hence, once $x_2$ has locally
equilibrated, which holds approximately when~$\rho$ is large, conditional averages of $\partial V$ at a fixed value of the collective variable over samples collected over a trajectory approximate the mean force $A'$, and,
as for ABF, no reweighting is needed.\footnote{
This estimator is related to the mean force integration of~\cite{MarinovaSalvalaglio2019}, which also obtains time-independent free energy estimates from history-dependent biased simulations by integrating a mean force.
There, however, the mean force is not computed from the forces $\partial_1V$, as in ABF~\cite{DarvePohorille2001}, but, as in umbrella integration~\cite{KastnerThiel2005}, from the biased density $p^{\rm b}_t$ and the bias potential $V^{\rm b}_t$, as $-\partial_1\ln p^{\rm b}_t-\partial_1V^{\rm b}_t$ averaged over the successive bias updates.}



\begin{figure}[!htb]
\centering
\includegraphics[width=\textwidth]{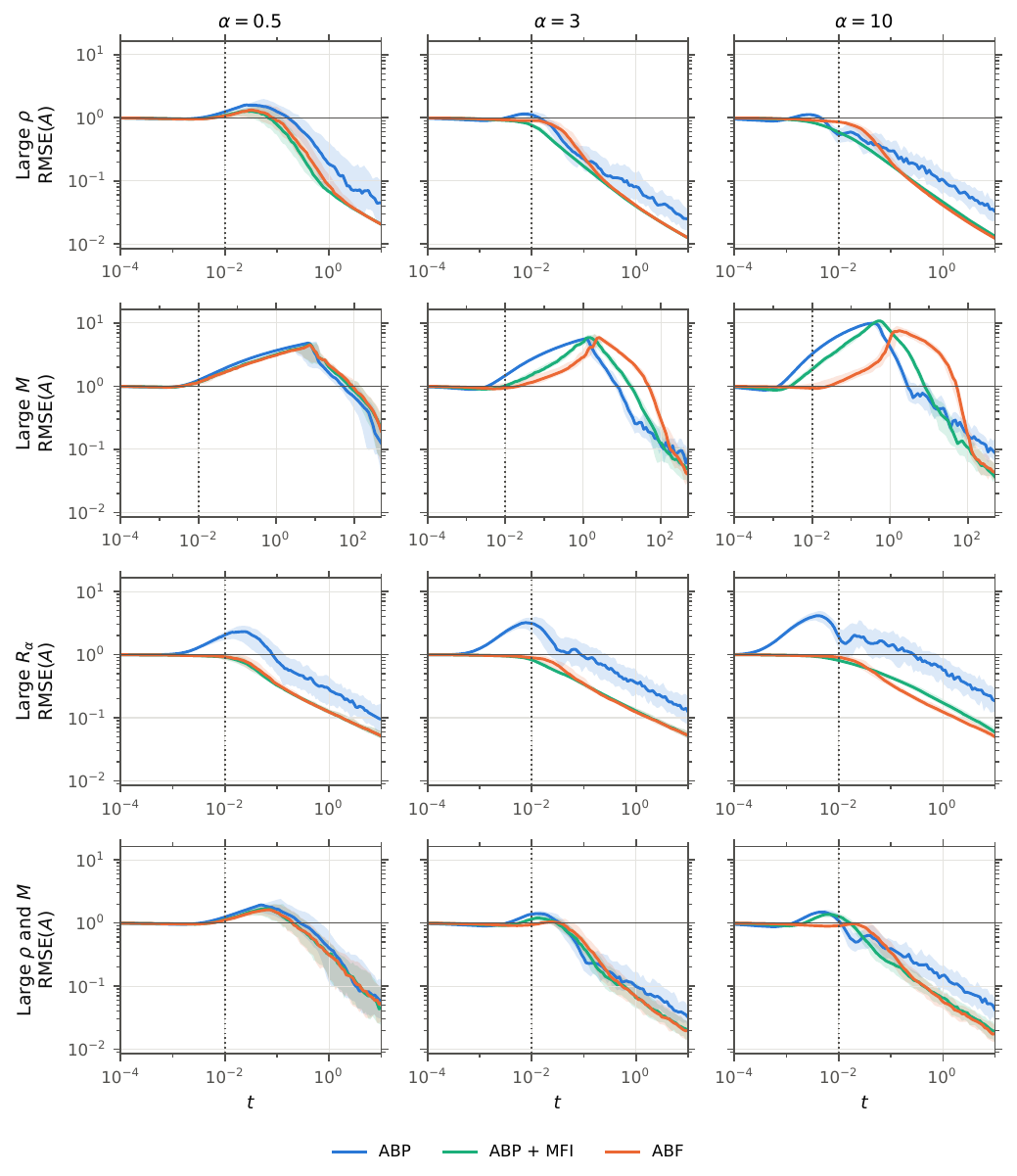}
\caption{Relative free energy error $\mathcal E(\widehat A_t)$
in the four considered regimes for $\alpha=0.5$, $3$ and $10$.
ABP and ABP+MFI use the same trajectories. Reconstructing $A$ by
mean force integration reduces the error of the density-based ABP
estimate to a level comparable to that of ABF.}
\label{fig:particles-fe-four-regimes}
\end{figure}

Figure~\ref{fig:particles-fe-four-regimes} shows that in all four regimes,
ABF yields smaller free energy errors than the density-based ABP
estimator, even in the large~$\rho$ and joint large~$\rho$, large~$M$ regimes where ABP reaches the opposite well sooner.
Applying mean force integration to the same ABP trajectories largely
closes this gap. The resulting errors are comparable to those of ABF
and are sometimes slightly smaller during the transient regime.
This comparison suggests that, one can combine
the faster exploration observed with ABP and the accuracy of
mean force integration, in the spirit of~\cite{hulm2025combining, FuEtAl2019}.

\section*{Acknowledgements}
This work benefited from a workshop organized in Roscoff in July 2026.
This event was funded by the European Research Council (ERC) under the European Union’s
Horizon 2020 research and innovation programme (grant agreement No 810367), project EMC2.
This work benefited from Hi! PARIS and State funding managed by the French National Research Agency (ANR) under grant ANR-25-CE40-6875 (project DySLoS) and under the France 2030 program, reference ANR-23-IACL-0005.
This research also benefited from support of the Swiss National Science Foundation (SNSF, Grant No. 10002757)

\section*{Declaration on the use of generative AI}
The nonlocal gradient-flow formulation of the partially biased ABF
dynamics (Lemma~\ref{lem:abf-gradient-flow}) was first inferred from interactions with  ChatGPT Astra (OpenAI).
The code used for the numerical experiments of Section~\ref{sec:num_exp}
was developed with the assistance of Claude Opus 5.5 (Anthropic), and was
reviewed and tested by the authors. Large language models were also used
for language editing and typographical corrections. The authors take full
responsibility for the content of this publication.

\newpage

\appendix


\begin{thebibliography}{99}

\bibitem{BGL}
D.~Bakry, I.~Gentil, and M.~Ledoux, 
\newblock \emph{Analysis and Geometry of Markov Diffusion Operators}, 
\newblock {Grundlehren der mathematischen Wissenschaften, Vol.~348, 
Springer, Cham, 2014}.
\newblock \href{https://doi.org/10.1007/978-3-319-00227-9}{doi:10.1007/978-3-319-00227-9}.


\bibitem{BarducciBussiParrinello2008}
A.~Barducci, G.~Bussi, and M.~Parrinello,
\newblock \emph{Well-tempered metadynamics: A smoothly converging and tunable free-energy method},
\newblock Physical Review Letters \textbf{100} (2008), no.~2, 020603.
\newblock \href{https://doi.org/10.1103/PhysRevLett.100.020603}{doi:10.1103/PhysRevLett.100.020603}.

\bibitem{ChipotPohorille2007}
C.~Chipot and A.~Pohorille (eds.),
\newblock \emph{Free Energy Calculations: Theory and Applications in Chemistry and Biology},
\newblock Springer Series in Chemical Physics, vol.~86, Springer, Berlin, 2007.
\newblock \href{https://doi.org/10.1007/978-3-540-38448-9}{doi:10.1007/978-3-540-38448-9}.

\bibitem{Chizat2022}
L.~Chizat,
\newblock \emph{Mean-field Langevin dynamics: Exponential convergence and annealing},
\newblock Transactions on Machine Learning Research (2022).
\newblock \href{https://openreview.net/forum?id=BDqzLH1gEm}{OpenReview:BDqzLH1gEm};
\href{https://arxiv.org/abs/2202.01009}{arXiv:2202.01009}.

\bibitem{ComerEtAl2015}
J.~Comer, J.~C.~Gumbart, J.~H\'enin, T.~Leli\`evre, A.~Pohorille, and C.~Chipot,
\newblock \emph{The adaptive biasing force method: Everything you always wanted to know but were afraid to ask},
\newblock Journal of Physical Chemistry B \textbf{119} (2015), no.~3, 1129--1151.
\newblock \href{https://doi.org/10.1021/jp506633n}{doi:10.1021/jp506633n}.

\bibitem{DarvePohorille2001}
E.~Darve and A.~Pohorille,
\newblock \emph{Calculating free energies using average force},
\newblock Journal of Chemical Physics \textbf{115} (2001), no.~20, 9169--9183.
\newblock \href{https://doi.org/10.1063/1.1410978}{doi:10.1063/1.1410978}.

\bibitem{FuEtAl2019}
H.~Fu, X.~Shao, W.~Cai, and C.~Chipot,
\newblock \emph{Taming Rugged Free Energy Landscapes Using an Average Force},
\newblock Accounts of Chemical Research \textbf{52} (2019), no.~11, 3254--3264,
\newblock \href{https://doi.org}{doi:10.1021/acs.accounts.9b00473}.

\bibitem{Hecht2012}
F.~Hecht,
\newblock \emph{New development in FreeFem++},
\newblock Journal of Numerical Mathematics \textbf{20} (2012), no.~3--4, 251--265.
\newblock \href{https://doi.org/10.1515/jnum-2012-0013}{doi:10.1515/jnum-2012-0013}.

\bibitem{HeninChipot2004}
J.~H\'enin and C.~Chipot,
\newblock \emph{Overcoming free energy barriers using unconstrained molecular dynamics simulations},
\newblock Journal of Chemical Physics \textbf{121} (2004), no.~7, 2904--2914.
\newblock \href{https://doi.org/10.1063/1.1773132}{doi:10.1063/1.1773132}.

\bibitem{HeninEtAl2022}
J.~H\'enin, T.~Leli\`evre, M.~R.~Shirts, O.~Valsson, and L.~Delemotte,
\newblock \emph{Enhanced sampling methods for molecular dynamics simulations [Article v1.0]},
\newblock Living Journal of Computational Molecular Science \textbf{4} (2022), no.~1, 1583.
\newblock \href{https://doi.org/10.33011/livecoms.4.1.1583}{doi:10.33011/livecoms.4.1.1583}.

\bibitem{HolleyStroock1987}
R.~A.~Holley and D.~W.~Stroock,
\newblock \emph{Logarithmic Sobolev inequalities and stochastic Ising models},
\newblock Journal of Statistical Physics \textbf{46} (1987), no.~5--6, 1159--1194.
\newblock \href{https://doi.org/10.1007/BF01011161}{doi:10.1007/BF01011161}.

\bibitem{hulm2025combining}
A. Hulm, R.P. Schiller, and C. Ochsenfeld,
\newblock \emph{Combining Fast Exploration with Accurate Reweighting in the OPES-eABF Hybrid Sampling Method},
\newblock Journal of Chemical Theory and Computation \textbf{21} (2025), no.~13, 6434.
\newblock \href{https://doi.org/10.1021/acs.jctc.5c00395}{doi:1021/acs.jctc.5c00395}.


\bibitem{InvernizziParrinello2020}
M.~Invernizzi and M.~Parrinello,
\newblock \emph{Rethinking metadynamics: From bias potentials to probability distributions},
\newblock Journal of Physical Chemistry Letters \textbf{11} (2020), no.~7, 2731--2736.
\newblock \href{https://doi.org/10.1021/acs.jpclett.0c00497}{doi:10.1021/acs.jpclett.0c00497}.

\bibitem{InvernizziParrinello2022}
M.~Invernizzi and M.~Parrinello,
\newblock \emph{Exploration vs convergence speed in adaptive-bias enhanced sampling},
\newblock Journal of Chemical Theory and Computation \textbf{18} (2022), no.~6, 3988--3996.
\newblock \href{https://doi.org/10.1021/acs.jctc.2c00152}{doi:10.1021/acs.jctc.2c00152}.

\bibitem{KangVermaSonpalShojiChipotPfaendtner2026}
C.~Kang, R.~Verma, A.~Sonpal, A.~Shoji, C.~Chipot, and J.~Pfaendtner,
\newblock \emph{A Force-Kernel Reformulation of the Extended-System Adaptive Biasing Force for Free-Energy Calculations},
\newblock Journal of Chemical Theory and Computation \textbf{22} (2026), no.~14, 7313--7325.
\newblock \href{https://doi.org}{doi:10.1021/acs.jctc.6c00879}.

\bibitem{KastnerThiel2005}
J.~K\"astner and W.~Thiel,
\newblock \emph{Bridging the gap between thermodynamic integration and umbrella sampling provides a novel analysis method: ``{U}mbrella integration''},
\newblock Journal of Chemical Physics \textbf{123} (2005), no.~14, 144104.
\newblock \href{https://doi.org/10.1063/1.2052648}{doi:10.1063/1.2052648}.

\bibitem{LaioParrinello2002}
A.~Laio and M.~Parrinello,
\newblock \emph{Escaping free-energy minima},
\newblock Proceedings of the National Academy of Sciences \textbf{99} (2002), no.~20, 12562--12566.
\newblock \href{https://doi.org/10.1073/pnas.202427399}{doi:10.1073/pnas.202427399}.

\bibitem{Lelievre2009}
T.~Leli\`evre,
\newblock \emph{A general two-scale criteria for logarithmic Sobolev inequalities},
\newblock Journal of Functional Analysis \textbf{256} (2009), no.~7, 2211--2221.
\newblock \href{https://doi.org/10.1016/j.jfa.2008.09.019}{doi:10.1016/j.jfa.2008.09.019}.

\bibitem{LelievreLinMonmarche2026}
T.~Leli\`evre, X.~Lin, and P.~Monmarch\'e,
\newblock \emph{Convergence rates for an adaptive biasing potential scheme from a Wasserstein optimization perspective},
\newblock Nonlinearity \textbf{39} (2026), no.~4, 045016.
\newblock \href{https://doi.org/10.1088/1361-6544/ae600c}{doi:10.1088/1361-6544/ae600c};
\href{https://arxiv.org/abs/2501.17979}{arXiv:2501.17979}.

\bibitem{LelievreRoussetStoltz2007}
T.~Leli\`evre, M.~Rousset, and G.~Stoltz,
\newblock \emph{Computation of free energy profiles with parallel adaptive dynamics},
\newblock Journal of Chemical Physics \textbf{126} (2007), no.~13, 134111.
\newblock \href{https://doi.org/10.1063/1.2711185}{doi:10.1063/1.2711185}.

\bibitem{LelievreRoussetStoltz2008}
T.~Leli\`evre, M.~Rousset, and G.~Stoltz,
\newblock \emph{Long-time convergence of an adaptive biasing force method},
\newblock Nonlinearity \textbf{21} (2008), no.~6, 1155--1181.
\newblock \href{https://doi.org/10.1088/0951-7715/21/6/001}{doi:10.1088/0951-7715/21/6/001}.

\bibitem{LelievreRoussetStoltz2010}
T.~Leli\`evre, M.~Rousset, and G.~Stoltz,
\newblock \emph{Free Energy Computations: A Mathematical Perspective},
\newblock Imperial College Press, London, 2010.
\newblock \href{https://doi.org/10.1142/p579}{doi:10.1142/p579}.

\bibitem{LelievreZhang2019}
T.~Leli\`evre and W.~Zhang,
\newblock \emph{Pathwise estimates for effective dynamics: The case of nonlinear vectorial reaction coordinates},
\newblock Multiscale Modeling \& Simulation \textbf{17} (2019), no.~3, 1019--1051.
\newblock \href{https://doi.org/10.1137/18M1186034}{doi:10.1137/18M1186034}.

\bibitem{MarinovaSalvalaglio2019}
V.~Marinova and M.~Salvalaglio,
\newblock \emph{Time-independent free energies from metadynamics via mean force integration},
\newblock Journal of Chemical Physics \textbf{151} (2019), no.~16, 164115.
\newblock \href{https://doi.org/10.1063/1.5123498}{doi:10.1063/1.5123498}.

\bibitem{OttoVillani2000}
F.~Otto and C.~Villani,
\newblock \emph{Generalization of an inequality by Talagrand and links with the logarithmic Sobolev inequality},
\newblock Journal of Functional Analysis \textbf{173} (2000), no.~2, 361--400.
\newblock \href{https://doi.org/10.1006/jfan.1999.3557}{doi:10.1006/jfan.1999.3557}.

\bibitem{Villani2003}
C.~Villani,
\newblock \emph{Topics in Optimal Transportation},
\newblock Graduate Studies in Mathematics, vol.~58, American Mathematical Society, Providence, RI, 2003.
\newblock \href{https://bookstore.ams.org/gsm-58}{AMS book page}.

\bibitem{WangLandau2001}
F.~Wang and D.~P.~Landau,
\newblock \emph{Efficient, multiple-range random walk algorithm to calculate the density of states},
\newblock Physical Review Letters \textbf{86} (2001), no.~10, 2050--2053.
\newblock \href{https://doi.org/10.1103/PhysRevLett.86.2050}{doi:10.1103/PhysRevLett.86.2050}.

\bibitem{tao_rmt}
T.~Tao,
\newblock \emph{Topics in Random Matrix Theory},
\newblock Graduate Studies in Mathematics, vol.~132, American Mathematical Society, Providence, RI, 2012.
\newblock \href{https://bookstore.ams.org/gsm-132/}{AMS book page}.

\end{thebibliography}
\end{document}